\documentclass[11pt]{amsart}

\usepackage[utf8]{inputenc}
\usepackage[T1]{fontenc}
\usepackage[a4paper, margin=2.7cm]{geometry}
\usepackage{amsmath, amsthm, amsfonts, amssymb}
\usepackage{mathrsfs}
\usepackage{booktabs}
\usepackage{array}
\usepackage{placeins}
\usepackage[colorlinks=true,linkcolor=blue,citecolor=blue,urlcolor=blue,breaklinks]{hyperref}

\newcommand{\R}{{\mathbb R}}
\newcommand{\C}{{\mathbb C}}
\newcommand{\N}{{\mathbb N}}
\newcommand{\Z}{{\mathbb Z}}
\newcommand{\Q}{{\mathbb Q}}
\newcommand{\F}{{\mathbb F}}
\newcommand{\pmin}{p_{\min}}
\newcommand{\Per}{\mathrm{Per}}
\newcommand{\inv}[1]{\overline{#1}}
\newcommand{\one}{\mathbf 1}
\DeclareMathOperator{\rad}{rad}
\DeclareMathOperator{\Gal}{Gal}

\DeclareMathOperator{\ord}{ord}
\DeclareMathOperator{\Stab}{Stab}
\DeclareMathOperator{\lcm}{lcm}

\theoremstyle{plain}
\newtheorem{theorem}{Theorem}[section]
\newtheorem{proposition}[theorem]{Proposition}
\newtheorem{lemma}[theorem]{Lemma}
\newtheorem{corollary}[theorem]{Corollary}
\newtheorem{mainthm}{Theorem}

\theoremstyle{definition}

\newtheorem{example}[theorem]{Example}
\newtheorem{remark}[theorem]{Remark}
\newtheorem{conjecture}[theorem]{Conjecture}

\numberwithin{equation}{section}

\makeatletter
\def\ps@headings{\ps@empty
  \def\@evenhead{\setTrue{runhead}\normalfont\scriptsize\hfil
    \def\thanks{\protect\thanks@warning}\leftmark{}{}\hfil}%
  \def\@oddhead{\setTrue{runhead}\normalfont\scriptsize\hfil
    \def\thanks{\protect\thanks@warning}\rightmark{}{}\hfil}%
  \def\@oddfoot{\normalfont\scriptsize\hfil\thepage\hfil}%
  \let\@evenfoot\@oddfoot
  \let\@mkboth\markboth}
\makeatother

\begin{document}

\title{On the vanishing of incomplete quadratic Gauss sums with a rational linear term}

\author{Antonio Pulido Iniesta}
\address{Departamento de Matem\'aticas, Universidad Aut\'onoma de Madrid, 28049 Madrid, Spain}
\email{antonio.pulidoi@estudiante.uam.es}


\begin{abstract}
We study when the incomplete quadratic Gauss sum $\sum_{k\in I}e\big((ak^2\pm\Lambda k)/q\big)$ vanishes, where $(a,q)=1$, $I$ is a bounded interval and $\Lambda=u/v\in\Q$ with $(u,v)=1$. For $\Lambda\in\Z$, that is, for the classical sums $\sum_{k=M+1}^{M+N}e\big((ak^2+bk)/q\big)$, we prove that they never vanish when $q$ is odd, nor when $q\equiv 2\pmod 4$ and $b$ is odd, nor when $4\mid q$ and $b$ is even, whereas in the remaining cases ($4\mid q$ with $b$ odd, and $q\equiv2\pmod4$ with $b$ even and $q/b$ not odd) cancellation in pairs produces vanishing sums over intervals of length $q/b$; moreover, when $q\equiv2\pmod4$, $q/2$ is squarefree and $b$ is even, sums with an odd number of terms never vanish. By means of a relative version, in operator form, of the theorem of R\'edei, de Bruijn and Schoenberg, we prove a lemma that removes from the quadratic part of the phase every prime of $q$ dividing $v$. With it we show that, if the part $w$ of $q$ coprime with $v$ is squarefree and we are not in the case $v=2$ with $q$ odd, the sum vanishes if and only if $vq$ divides the number $L$ of integers of $I$ (or $vq/2$ divides $L$ in an explicit even case). For $v=2$ and $q$ odd and squarefree we describe all the vanishing intervals: apart from complete sums, the vanishing only occurs through cancellation in pairs. For moduli with square factors we give several sufficient conditions for non-vanishing, based on a reduction of the modulus and on the theorems of Mann and Lam--Leung, together with a reformulation of the problem as a sum of squares in terms of Ramanujan sums. As an application, we prove for every squarefree modulus the conjecture of Chamizo, Raboso and Santill\'an on the existence and uniqueness of plateaux of probability in the suddenly expanded quantum infinite well, and we prove the non-existence of plateaux for new families of non-squarefree moduli.
\end{abstract}

\maketitle

\tableofcontents

\section{Introduction}\label{sec:intro}

Let $a,q\in \Z^{+}$ be coprime, $q>\Lambda\in \Q_{>1}$ and $I\subset \R$ an interval of length $q/\Lambda$ with no integers at its endpoints. We are interested in studying when the following sum vanishes or not:
\begin{equation}\label{eq:S}
    S:=\sum_{k\in I}e\Big(\frac{ak^{2}\pm\Lambda k}{q}\Big),
\end{equation}
for some choice of sign, where $e(x)=e^{2\pi i x}$. It is important to stress that the role played by the chosen interval $I$ is key, since one might think that, given an interval, we can always translate it freely and the cancellation of the sum will not change. This is not so, because the exponent of the exponential is not invariant under translations. For example, if we take $2\Lambda=q=3$ and $I=(-1/2,3/2)$, then $S=1-e(a/q)\ne 0$. However, if we take $I=(1/2,5/2)$, it is easy to check that $S=0$. On the other hand, if we consider translations modulo $q$, then the vanishing of the sum with interval $I$ holds if and only if the vanishing of the sum with interval $I+q$ holds, so if there exists an interval for which the sum vanishes (resp.\ does not vanish), so do infinitely many disjoint intervals separated from it by a multiple of $q$.

This problem has its origin in the article of Chamizo, Raboso and Santill\'an \cite{CRS}, which studies the appearance of \emph{plateaux of probability} (intervals in which the probability density is constant) in an infinite potential well that undergoes a sudden expansion by a factor $\Lambda$, observed at fractional times $t=\frac aqT$, a phenomenon that had been noticed numerically by Aslangul \cite{Aslangul}. According to \cite[Proposition~3.2]{CRS}, a nonsingular point lies in a plateau if and only if a sum of the form \eqref{eq:S} vanishes (for odd $q$; for even $q$, a variant that we study in Section~\ref{sec:crs}). In \cite{CRS} the case of \emph{fragmentation} ($\Lambda>q$ if $q$ is odd, $\Lambda>q/2$ if $q$ is even), in which the $q$ (or $q/2$) translated copies of the initial wave do not overlap and the density breaks into blocks separated by zones of zero probability, is distinguished from the case without fragmentation, in which the copies interfere. In the first case the interval $I$ contains at most one integer and all the plateaux are trivial. In the second one, which is the one corresponding to our hypothesis $q>\Lambda$, the following conjecture is posed \cite[Conjecture~6.2]{CRS}: \emph{if there is no fragmentation and $\Lambda\in\Q$, there exists a plateau if and only if $2N_0\Lambda$ is an odd integer, and in that case it is unique} (here $N_0$ is the index of the initial state, which in \eqref{eq:S} corresponds to $N_0=1$).

\subsection{Classical incomplete quadratic Gauss sums}\label{subsec:classical}

One of the most important consequences, in our opinion, of the methods developed in this paper is that, if we are interested in studying the vanishing of incomplete quadratic Gauss sums with a linear term of the form
\begin{equation}\label{eq:classical}
    S(a,b,q,M,N)=\sum_{k=M+1}^{M+N}e\Big(\frac{ak^{2}\pm bk}{q}\Big), \quad \text{with $a,b,q\in \Z^{+}$, $\gcd(a,b,q)=1$, $M\in \Z$, $N\ge 1$,}
\end{equation}
then everything reduces to a particular case of our original sums. Indeed, if $d=(a,q)$, $a=da'$ and $q=dq'$, then $S(a,b,q,M,N)$ is simply the sum \eqref{eq:S} with $q'$ in place of $q$, $a'$ in place of $a$ and $\Lambda=b/d$ (note that $(b,d)=1$), taken over an interval containing the $N$ integers $M+1,\dots,M+N$. In particular, if $d=1$, we obtain the case $\Lambda\in\Z$. When $d<b<q$ and $N\in\{\lfloor q/b\rfloor,\lceil q/b\rceil\}=:\mathcal N(q,b)$, this is exactly the situation of \eqref{eq:S}. This allows us to obtain vanishing results that we, at least, have not been able to find published in any article. The size of these sums has been studied extensively (see, for instance, \cite{Lehmer, BerryGoldberg, EMY}), but the only article we have found that deals with the vanishing of sums of this form, instead of dealing with their asymptotic behaviour or with other types of exponential sums, is \cite{CRS}, and in this paper we shall see that there are cases not covered by that work. Note also that $S(a,b,q,M,N)$ only depends on $b$ modulo $q$ and that changing $b$ into $-b$ amounts to changing the sign, so in what follows we may take $b\in\Z$ arbitrary, including $b=0$.

On the other hand, the natural thing, if one is only interested in the arithmetic problem \eqref{eq:classical}, would be to ask $N<q$ or even to allow any $N\ge1$. This does not agree with what we require in \eqref{eq:S}, since there were physical reasons that forced us to impose such a specific restriction on the interval $I$. However, it is important to stress that in most of our proofs we do not use at any moment that the interval $I$ has length exactly $q/\Lambda$, nor that $\Lambda>1$: we simply use the number of integers that it contains, which we shall denote by $L$. This is crucial for arithmetic applications beyond physics. Therefore, from Section~\ref{sec:prelim} on we work with arbitrary bounded intervals and arbitrary $\Lambda\in\Q$, and we indicate explicitly the places where the physical restrictions are used (\S\ref{subsec:pairs-even}, part of \S\ref{subsec:consequences}, some results of Section~\ref{sec:nonsquarefree} and Section~\ref{sec:crs}).

\subsection{Main results}\label{subsec:main}

We now state our main results in the classical language of \eqref{eq:classical}. The first one concerns the case $(a,q)=1$, that is, $\Lambda\in\Z$.

\begin{mainthm}\label{thmA}
Let $a,q\in \Z^{+}$ be coprime with $q$ odd and let $b\in \Z$. Then $S(a,b,q,M,N)\ne 0$ for every $M\in \Z$, every $N\ge 1$ and any choice of sign. In particular, for $b=0$, the incomplete quadratic Gauss sums
\[
\sum_{k=M+1}^{M+N}e\Big(\frac{ak^{2}}{q}\Big)
\]
never vanish if $q$ is odd.
\end{mainthm}

\begin{mainthm}\label{thmB}
Let $a,q\in \Z^{+}$ be coprime and let $b\in \Z$.
\begin{enumerate}
    \item If $q\equiv 2\pmod{4}$ and $b$ is odd, or $4\mid q$ and $b$ is even, then $S(a,b,q,M,N)\ne 0$ for every $M\in \Z$, every $N\ge 1$ and any choice of sign.
    \item If $q\equiv 2\pmod 4$ with $q/2$ squarefree, $b$ is even and $N$ is odd, then $S(a,b,q,M,N)\neq0$ for every $M\in\Z$ and any choice of sign.
    \item If $1<b<q$ and either $4\mid q$ and $b$ is odd, or $q\equiv 2\pmod{4}$, $b$ is even and $q/b$ is not odd, then there exist $M\in\Z$ and $N\in \mathcal N(q,b)$ such that $S(a,b,q,M,N)=0$; more precisely, there exists an interval of length $q/b$ with no integers at its endpoints on which the sum vanishes.
\end{enumerate}
In particular, together with Theorem~\ref{thmA}, for $1<b<q$ the question of whether there exists an interval of length $q/b$, with no integers at its endpoints, on which the sum vanishes is decided in every case except when $q\equiv 2\pmod 4$, $b$ is even, $q/b$ is odd and $q/2$ is not squarefree.
\end{mainthm}

For the case $(a,q)>1$ we need some notation. Given $A,B,Q\in\Z$ with $Q\ge1$ and $\gcd(A,B,Q)=1$, let $d=\gcd(A,Q)$ and let $w$ be the largest divisor of $Q$ coprime with $d$, that is, $w=\prod_{p\nmid d}p^{v_p(Q)}$.

\begin{mainthm}\label{thmC}
Let $A,B,Q$ be as above with $d\ge2$. Suppose that $w$ is squarefree and that it is not simultaneously true that $d=2$ and $Q/2$ is odd. Then, for every $M\in\Z$ and every $N\ge1$:
\begin{enumerate}
\item if $w$ is odd, $S(A,B,Q,M,N)=0$ if and only if $Q\mid N$;
\item if $w$ is even and $B$ is odd, then $S(A,B,Q,M,N)=0$ if and only if $\frac{Q}{2}\mid N$, while if $w$ and $B$ are both even, then $S(A,B,Q,M,N)=0$ if and only if $Q\mid N$.
\end{enumerate}
In particular, $S(A,B,Q,M,N)\neq0$ if $1\le N<Q/2$.
\end{mainthm}

The excluded case $d=2$ with $Q/2$ odd is the one in which the sum can vanish by cancellation in pairs, and it is described completely in the squarefree case by the following result.

\begin{mainthm}\label{thmD}
Let $q$ be odd and squarefree, $\gcd(a,q)=1$ and $u$ odd. Then, for every $M\in\Z$ and $N\ge1$:
\[
\sum_{k=M+1}^{M+N}e\Big(\frac{2ak^2\pm uk}{2q}\Big)=0\iff N\text{ is even and }\Big(2q\mid N\ \text{ or }\ q\mid 2M+N+1\pm u\,\inv{2a}\Big),
\]
where $\inv{2a}$ denotes the inverse of $2a$ modulo $q$. In particular, for a fixed length $N<2q$, the double centre $2M+N+1$ of the intervals that make the sum vanish is uniquely determined modulo $q$.
\end{mainthm}

Finally, as an application of the previous results, we obtain the following.

\begin{mainthm}\label{thmE}
Conjecture~6.2 of \cite{CRS} is true for every squarefree $q$. Moreover, without fragmentation and with $\Lambda\in\Q$, there are no plateaux whenever $2N_0\Lambda$ is an even integer (for every $q$), and whenever $2N_0\Lambda\notin\Z$ and the part of $q$ coprime with the denominator of $N_0\Lambda$ (resp.\ $2N_0\Lambda$ if $q$ is even) is squarefree.
\end{mainthm}

\subsection{Methods}

The basic tool is the theorem of R\'edei, de Bruijn and Schoenberg \cite{deBruijn, Schoenberg, LL}, which describes the rational linear relations among $n$-th roots of unity. We use it in the form of a product of averaging operators, valid for coefficients in a cyclotomic field linearly disjoint from $\Q(\zeta_n)$ (Lemma~\ref{lem:7.1}). Combined with Bézout's identity, which splits the $vq$-th roots of unity of our sum into roots of coprime orders, completion of squares, quadratic non-residues and an elementary study of when two pairs of roots of unity have the same sum, this yields the results above. For an integer linear coefficient we argue by induction on the modulus, and for moduli with square factors we also use the trace over suitable cyclotomic subfields, the theorems of Mann \cite{Mann} and Lam--Leung \cite{LL}, and injectivity arguments. Finally, the reformulation of the problem in terms of Ramanujan sums rests on Parseval's identity.

\subsection{Organization of the paper}

In Section~\ref{sec:prelim} we fix the notation and we present the vanishing criterion that underlies the whole paper: a relative version of the theorem of R\'edei, de Bruijn and Schoenberg written in operator form. In Section~\ref{sec:integer} we solve the case $\Lambda\in\Z$, proving Theorem~\ref{thmA} and part of Theorem~\ref{thmB}; it starts with the cancellation in pairs for even moduli, which produces existence results. In Section~\ref{sec:mainlemma} we prove a lemma that removes from the quadratic part the primes of $q$ dividing the denominator of $\Lambda$. In Section~\ref{sec:squarefree} we characterize completely the vanishing when the remaining modulus is squarefree, both with a twist of order at least $3$ and of order $2$, and we deduce Theorems~\ref{thmB}, \ref{thmC} and \ref{thmD}. In Section~\ref{sec:nonsquarefree} we collect several results that do not require any squarefree hypothesis, obtained through the reduction of the modulus, the theorems of Mann and Lam--Leung, and injectivity arguments, and we translate them into the classical language of \eqref{eq:classical}. In Section~\ref{sec:ramanujan} we turn an initial idea based on Ramanujan sums into an identity expressing the vanishing as a sum of squares, which gives proofs by Cauchy--Schwarz for prime and prime power moduli. In Section~\ref{sec:crs} we prove Theorem~\ref{thmE}. Finally, in Section~\ref{sec:open} we state some conjectures and open problems, and in Section~\ref{sec:examples} we collect in a table several examples in which our theorems decide the vanishing.

\section{Notation and preliminaries}\label{sec:prelim}

\subsection{Notation}\label{subsec:notation}

We write $\zeta_n=e(1/n)$ and, as before, $I\subset\R$ denotes a bounded interval and $L$ the number of integers that it contains. If $L\ge1$, we call $k_0$ the smallest of them, so that $I\cap\Z=\{k_0,k_0+1,\dots,k_0+L-1\}$, and we define the \emph{double centre} of $I$ as
\[
D(I)=2k_0+L-1,
\]
that is, the sum of the smallest and the largest integer of $I$, which will play a very relevant role later on. If $\kappa\in\Z$, we write $I+\kappa=\{x+\kappa:\ x\in I\}$, which contains the $L$ integers $k_0+\kappa,\dots,k_0+\kappa+L-1$. In turn, we fix $a,q\in\Z^+$ coprime and $\Lambda=u/v$ with $\gcd(u,v)=1$ and we put
\begin{equation}\label{eq:Sgeneral}
f(k)=avk^2\pm uk,\qquad S=\sum_{k\in I}e\Big(\frac{f(k)}{vq}\Big)=\sum_{k\in I}e\Big(\frac{ak^2\pm\Lambda k}{q}\Big).
\end{equation}
This is the sum \eqref{eq:S}, except that here we do not impose any condition on $L$ nor on the size of $\Lambda$ (see \S\ref{subsec:classical}). We split $vq$ into the part formed by the primes dividing $v$ and the part coprime with $v$:
\begin{equation}\label{eq:Pw}
P=\prod_{p\mid v}p^{v_p(vq)},\qquad w=\frac{vq}{P}=\prod_{p\nmid v}p^{v_p(q)} .
\end{equation}
Thus $\gcd(P,w)=1$, every prime dividing $P$ divides $v$, and $w$ is the part of $q$ coprime with $v$. Observe that $P$ is the largest divisor of $vq$ all of whose primes divide $v$ and such that $\gcd(P,vq/P)=1$ (this will be relevant in Section~\ref{subsec:injectivity}). We shall also use the \emph{radical} $\rad(n)=\prod_{p\mid n}p$, and, for $n\ge2$, $\pmin(n)$ denotes the smallest prime factor of $n$. For an integer $x$ coprime with $n$, $\inv x$ denotes its inverse modulo $n$ when the modulus is clear from the context.

\subsection{Linear disjointness}\label{subsec:disjoint}

We recall here some basic notions about linear disjointness for those readers who are not familiar with the concept. If $K$ and $L$ are two field extensions of $k$, they are said to be linearly disjoint over $k$ if every subset of $K$ that is linearly independent over $k$ is also linearly independent over $L$ and vice versa, that is, $L$ does not provide any new relation among the elements of $K$ that did not already exist and vice versa. This is very useful because if $K=k(\alpha)$, where $\alpha$ has minimal polynomial $P(x)$ of degree $n$ over $k$, then the fact that $K$ and $L$ are linearly disjoint over $k$ implies that the $k$-basis $\{1,\alpha, \dots,\alpha^{n-1}\}$ of $K$ is also linearly independent over $L$, so $P(x)$ must still be the minimal polynomial of $\alpha$ over $L$. Indeed, if there existed $R(x)\in L[x]$ of degree $m<n$ such that $R(\alpha)=0$, then there would exist coefficients $c_{0},\dots,c_{m}\in L$ such that $c_{0}+c_{1}\alpha+\cdots+ c_{m}\alpha^{m}=0$, but this is impossible because they are independent over $L$. Hence, the minimal polynomial of $\alpha$ over $L$ must have degree $n$, be monic and divide $P(x)$, which is also monic, so it is equal to $P(x)$. Moreover, using Proposition~14.4.19 and Corollary~14.4.20 of \cite{DF} one shows that if $K/k$ is a Galois extension and $L/k$ is any extension such that $K\cap L=k$, then $[KL:k]=[K:k][L:k]$, which is equivalent to $K$ and $L$ being linearly disjoint over $k$. Conversely, if two extensions are linearly disjoint over $k$, then their intersection is $k$.

Since $\Q(\zeta_s)\cap\Q(\zeta_t)=\Q(\zeta_{(s,t)})$, the cyclotomic fields $\Q(\zeta_s)$ and $\Q(\zeta_t)$ are linearly disjoint over $\Q$ whenever $(s,t)=1$. In particular, the cyclotomic polynomial $\Phi_s(x)$ remains irreducible over $\Q(\zeta_t)$, so if a polynomial with coefficients in $\Q(\zeta_t)$ vanishes at a primitive $s$-th root of unity, then it is divisible by $\Phi_s(x)$. This is what we mean throughout the paper when we say ``by linear disjointness''.

\subsection{Vanishing sums of roots of unity}\label{subsec:vanishing}

We shall use the main theorem of \cite{LL}, which tells us that if $m=\prod_{i=1}^{r}p_{i}^{\alpha_{i}}$, then for a sum of $n$ $m$-th roots of unity to vanish it must hold that $n$ can be written as a linear combination of the prime factors $p_{i}$ with non-negative coefficients, that is, $n\in\N p_{1}+\cdots +\N p_{r}$. In particular, if $n<\pmin(m)$, then the sum cannot vanish. We shall refer to this result as the theorem of Lam--Leung.

We shall also need a result of R\'edei, de Bruijn and Schoenberg \cite{deBruijn, Schoenberg}, in the form given in \cite[Theorem~2.2]{LL}, which tells us what relations among the coefficients of a polynomial are imposed by its divisibility by a cyclotomic polynomial. Let $P=p_{1}^{a_{1}}\cdots p_{s}^{a_{s}}$ and, following the notation of \cite[Section~2]{LL}, let $\zeta=\zeta_{P}$ and $G=\Z[x]/(x^{P}-1)=\langle x\rangle$, so that the ring homomorphism $\psi: G \to \Z[\zeta]$ given by $\psi(x)=\zeta$ is simply the evaluation of the polynomials of $G$ at the point $\zeta$, and its kernel consists of all those polynomials divisible by $\Phi_{P}(x)$. Continuing with their notation, $P_{i}$ is the subgroup of $G$ generated by $x^{P/p_{i}}$, so if we write $s_{i}:=P/p_{i}$, we have $\sigma(P_{i})=\sum_{t=0}^{p_{i}-1}x^{ts_{i}}$, which is also in the kernel of $\psi$, as shown in \cite{LL}. Now, the elements of $G \cdot \sigma(P_{i})$ are of the form $\big(\sum_{c=0}^{P-1}a_{c}x^{c}\big)\big(\sum_{t=0}^{p_{i}-1}x^{ts_{i}}\big)=\sum_{r\bmod{P}}A_{r,i}x^{r}$ with $A_{r,i}:=\sum_{c\equiv r \bmod{s_i}}a_{c}$ for certain $a_{c}\in \Z$. Thus, applying \cite[Theorem~2.2]{LL}, we have that, if $Q(x)=\sum_{r \bmod{P}}A_{r}x^{r}\in \ker(\psi)$, then
\begin{equation}\label{eq:RdBS}
    A_{r}=\sum_{i=1}^{s}g_{i}(r \bmod{s_{i}}), \quad \text{where} \quad g_{i}(r)=A_{r,i}=\sum_{c\equiv r\bmod{s_{i}}}a_{c} \quad \text{are $s_{i}$-periodic functions.}
\end{equation}
In particular, if $s=1$ and $P=p^{k}$, then $A_{r}$ is a $P/p$-periodic function of $r$, so $A_{r}=A_{r+P/p}$, and if $P=p$, then all the $A_{r}$ are equal.

\begin{remark}\label{rem:5.4}
In our applications we shall apply \cite[Theorem~2.2]{LL} to a polynomial with coefficients in $\Z[\zeta_{w}]$, with $(P,w)=1$, instead of with integer coefficients as that theorem requires. However, $\{1,\zeta_{w},\dots, \zeta_{w}^{\varphi(w)-1}\}$ is a $\Z$-basis of $\Z[\zeta_{w}]$, since $\Phi_{w}(\zeta_{w})=0$ reduces each power of $\zeta_{w}$ to a $\Z$-linear combination of the previous powers. Hence, it suffices to apply \cite[Theorem~2.2]{LL} to each coordinate of $Q(x)$ in this basis to obtain what we want.

Indeed, let $Q(x)=\sum_{j=0}^{\varphi(w)-1}Q_{j}(x)\zeta_{w}^{j}$ with $Q_{j}(x)\in G=\Z[x]/(x^{P}-1)$. Next, we extend $\psi$ to a map
\[\tilde{\psi}: \Z[\zeta_{w}][x]/(x^{P}-1)\to \Z[\zeta_{w},\zeta]\]
such that
\begin{equation}\label{eq:5.6}
    \tilde{\psi}(Q(x))=\sum_{j=0}^{\varphi(w)-1}\psi(Q_{j}(x))\zeta_{w}^{j}=\sum_{j=0}^{\varphi(w)-1}Q_{j}(\zeta)\zeta_{w}^{j}=Q(\zeta)=0.
\end{equation}
Now, since $(P,w)=1$, $\Phi_{w}(x)$ is still irreducible over $\Q(\zeta)$, so it is the minimal polynomial of $\zeta_{w}$ over $\Q(\zeta)$ and $[\Q(\zeta_{w},\zeta):\Q(\zeta)]=\varphi(w)$. Moreover, every power of $\zeta_{w}$ reduces to a $\Z$-linear combination of $\{1,\zeta_{w},\dots, \zeta_{w}^{\varphi(w)-1}\}$, in particular, to a $\Q(\zeta)$-linear combination. Thus, this set is a generating set of $\Q(\zeta_{w},\zeta)$ over $\Q(\zeta)$, linearly independent over $\Q(\zeta)$ (by the irreducibility of $\Phi_{w}(x)$ over $\Q(\zeta)$) and of size equal to the dimension. Consequently, $\{1,\zeta_{w},\dots, \zeta_{w}^{\varphi(w)-1}\}$ is a $\Q(\zeta)$-basis of $\Q(\zeta_{w},\zeta)$, so using \eqref{eq:5.6} we deduce that $Q_{j}(x)\in \ker(\psi)$ for each $j=0,\dots, \varphi(w)-1$. Therefore, the coefficients of $Q_{j}(x)$ can be written as a sum of $s$ $s_{i}$-periodic functions with values in $\Z$, so that the coefficients of $Q(x)$, that is, the $A_{r}$, can be written as a sum of $s$ $s_{i}$-periodic functions with values in $\Z[\zeta_{w}]$. In other words, \eqref{eq:RdBS} holds where the functions $g_{i}$ actually take values in $\Z[\zeta_{w}]$, which is what it must be since $A_{r}\in \Z[\zeta_{w}]$.
\end{remark}

\subsection{The vanishing criterion}\label{subsec:criterion}

The aim of the following lemma is to encompass, and generalize, the idea behind Remark~\ref{rem:5.4}, gathering all the relations that the vanishing of the sum imposes on its coefficients. Moreover, a characterization using the discrete Fourier transform is also given. Let $n\ge1$ and let $\mathcal P(n)$ be the set of primes dividing $n$. For a field $K\subseteq\C$ and a divisor $d\mid n$, we define
\[
\Per_d(\Z/n;K)=\{c:\Z/n\to K:\ c(j+d)=c(j)\ \text{for every }j\}.
\]
For $p\in\mathcal P(n)$ we define the averaging operator
\[
(E_pc)(j)=\frac1p\sum_{i=0}^{p-1}c\Big(j+i\frac np\Big).
\]
Note that the operators $E_p$ commute with each other, are projections ($E_p^2=E_p$) and their image is $\Per_{n/p}(\Z/n;K)$. On the other hand, for $c:\Z/n\to\C$ we write $\widehat c(t)=\sum_{j\in\Z/n}c(j)\zeta_n^{tj}$.

\begin{lemma}[Vanishing criterion]\label{lem:7.1}
Let $n,m\ge1$ with $\gcd(n,m)=1$, $K=\Q(\zeta_m)$ and $c:\Z/n\to K$. The following are equivalent:
\begin{enumerate}
\item[\textup{(a)}] $\sum_{j\in\Z/n}c(j)\zeta_n^j=0$;
\item[\textup{(b)}] $\widehat c(t)=0$ for every $t\in(\Z/n)^\times$;
\item[\textup{(c)}] $\prod_{p\in\mathcal P(n)}(I-E_p)\,c=0$;
\item[\textup{(d)}] $c\in\sum_{p\in\mathcal P(n)}\Per_{n/p}(\Z/n;K)$.
\end{enumerate}
\end{lemma}

\begin{proof}
(a)$\Rightarrow$(b). Let $L_0=\Q(\zeta_{nm})$ and $E=\Q(\zeta_n)$. Since $\gcd(n,m)=1$, by Bézout's identity there exist integers $x,y$ such that $xn+ym=1$, so $\zeta_{nm}=\zeta_m^{x}\zeta_n^{y}$ and $EK=L_0$. Moreover, $E/\Q$ and $K/\Q$ are Galois extensions and, since $(n,m)=1$, $E\cap K=\Q(\zeta_{(n,m)})=\Q$, that is, $E$ and $K$ are linearly disjoint over $\Q$ (see \S\ref{subsec:disjoint}). Thus, resorting to Proposition~14.4.19 of \cite{DF}, we conclude that $\Gal(L_0/K)\cong \Gal(E/\Q)\cong(\Z/n\Z)^\times$, the isomorphism being given by restriction to $E$. Thus, for each $t\in(\Z/n)^\times$ there exists $\sigma_t$ that fixes $K$ and satisfies $\sigma_t(\zeta_n)=\zeta_n^t$. Applying $\sigma_t$ to (a) we obtain $\widehat c(t)=0$.

(b)$\Rightarrow$(a). Take $t=1$.

(b)$\Leftrightarrow$(c). A direct computation gives
\[
\widehat{E_pc}(t)=\frac1p\sum_{i=0}^{p-1}\zeta_p^{-ti}\,\widehat c(t)=\one_{p\mid t}\,\widehat c(t).
\]
Therefore $\widehat{\prod_p(I-E_p)c}(t)=\one_{\gcd(t,n)=1}\,\widehat c(t)$, and the Fourier transform is injective.

(c)$\Rightarrow$(d). Expanding the product we get
\[
c=c-\prod_p(I-E_p)c=\sum_{\emptyset\neq E\subseteq\mathcal P(n)}(-1)^{|E|+1}\prod_{p\in E}E_pc.
\]
Hence, it suffices to note that each summand belongs to $\Per_{n/p}(\Z/n;K)$ for any $p\in E$.

(d)$\Rightarrow$(c). The operator $I-E_p$ annihilates $\Per_{n/p}$ and the operators commute.
\end{proof}

\begin{remark}\label{rem:7.2}
\begin{enumerate}
\item The case $m=1$ is the classical theorem of R\'edei, de Bruijn and Schoenberg \cite{deBruijn, Schoenberg}; see \cite[Theorem~2.2]{LL} and \eqref{eq:RdBS}. Remark~\ref{rem:5.4} is the implication (a)$\Rightarrow$(d) for $K=\Q(\zeta_w)$.
\item If $n$ is squarefree, the Chinese remainder theorem identifies $\Z/n$ with $\prod_{p\mid n}\F_p$. The translation by $n/p$ acts only on the $p$-coordinate, and it does so by adding a multiple of a generator of $\F_p$, namely $n/p$. Hence, $\Per_{n/p}$ is the space of functions that do not depend on the $p$-coordinate since, as $n$ is squarefree, $n/p$ is a unit modulo $p$ and, therefore, for each $j\in\Z/n$ one can always take an $i$ such that $j+i\cdot \frac{n}{p}\equiv 0 \pmod{p}$.
\item We shall also use (b) for functions with values in $\C$, since the equivalence (b)$\Leftrightarrow$(c) does not require any arithmetic hypothesis on the field $K$.
\end{enumerate}
\end{remark}

\subsection{Some elementary lemmas}\label{subsec:elementary}

\begin{lemma}\label{lem:9.1}
Let $z_1,z_2,z_3,z_4\in\C$ be of modulus $1$ with $z_1+z_2=z_3+z_4$. Then one of these two things holds: $\{z_1,z_2\}=\{z_3,z_4\}$ or $z_1+z_2=z_3+z_4=0$.
\end{lemma}

\begin{proof}
Let $\lambda=z_1+z_2\neq0$. Since $\bar z_i=z_i^{-1}$, we have $\bar \lambda=(z_1+z_2)/(z_1z_2)$, so $z_1z_2=\lambda/\bar \lambda$. In the same way, $z_3z_4=\lambda/\bar \lambda$. Thus, $\{z_1,z_2\}$ and $\{z_3,z_4\}$ are both the set of roots of $X^2-\lambda X+\lambda/\bar \lambda$.
\end{proof}

\begin{lemma}\label{lem:9.2}
Let $P\ge2$, let $\theta$ be a primitive $P$-th root of unity, $c\in\Z$ with $\gcd(c,P)=1$ and $\omega=\theta^c$. Let $y_1,y_2\in\Z$ and $t_1,t_2\in\{1,\dots,P-1\}$ be such that
\[
\theta^{y_1}(1-\omega^{t_1})+\theta^{y_2}(1-\omega^{t_2})=0.
\]
Then $t_1+t_2=P$, or $P$ is even, $t_1=t_2$ and $y_1-y_2\equiv P/2\pmod P$.
\end{lemma}

\begin{proof}
We apply Lemma~\ref{lem:9.1} to $z_1=\theta^{y_1}$, $z_2=\theta^{y_2}$, $z_3=\theta^{y_1}\omega^{t_1}$ and $z_4=\theta^{y_2}\omega^{t_2}$. Since $\omega$ is primitive of order $P$ and $P\nmid t_1$, it cannot be $z_1=z_3$. If $\{z_1,z_2\}=\{z_3,z_4\}$, then $z_1=z_4$ and $z_2=z_3$, so $\omega^{t_1+t_2}=z_3z_4/(z_1z_2)=1$. Hence $P\mid t_1+t_2$ and, since $2\le t_1+t_2\le 2P-2$, it follows that $t_1+t_2=P$. In the other case, $z_1=-z_2$ gives $\theta^{y_1-y_2}=-1$. This forces $P$ to be even and $y_1-y_2\equiv P/2\pmod P$. Moreover, $z_3=-z_4$ then gives $\omega^{t_1-t_2}=1$, that is, $t_1=t_2$.
\end{proof}

\begin{lemma}\label{lem:9.3}
Let $w\ge1$, $P\ge2$ with $\gcd(w,P)=1$, $\phi:\Z/w\to\C$ arbitrary and $\theta$ a primitive $P$-th root of unity. If $I$ contains $L$ integers and $wP\mid L$, then $\sum_{k\in I}\phi(k\bmod w)\,\theta^k=0$.
\end{lemma}

\begin{proof}
It suffices to treat $L=wP$, splitting the integers of $I$ into groups of $wP$ consecutive ones. The map $k\mapsto(k\bmod w,k\bmod P)$ is a bijection from $I\cap\Z$ onto $\Z/w\times\Z/P$ and $\theta^k$ only depends on $k\bmod P$. Hence the sum is $\big(\sum_x\phi(x)\big)\big(\sum_{y\in\Z/P}\theta^y\big)=0$.
\end{proof}

The following lemma will allow us later on to assume without loss of generality that $b=0$.

\begin{lemma}\label{lem:9.4}
Let $w$ be odd, $\gcd(a,w)=1$, $b\in\Z$ and $\theta\in\C^\times$. Let $\kappa\in\Z$ with $2a\kappa\equiv b\pmod w$. Then
\[
\sum_{k\in I}e\Big(\frac{ak^2+bk}{w}\Big)\theta^k=e\Big(\frac{-a\kappa^2}{w}\Big)\theta^{-\kappa}\sum_{j\in I+\kappa}e\Big(\frac{aj^2}{w}\Big)\theta^j .
\]
In particular, the interval $I+\kappa$ has the same number of integers as $I$ and double centre $D(I)+2\kappa$.
\end{lemma}

\begin{proof}
We have $ak^2+bk\equiv a(k+\kappa)^2-a\kappa^2\pmod w$. It suffices to make the change $j=k+\kappa$.
\end{proof}

\subsection{Irrational values of \texorpdfstring{$\Lambda$}{Lambda}}

Although this paper is devoted to $\Lambda\in\Q$, the case of irrational $\Lambda$ can be dealt with easily in many situations.

\begin{remark}\label{rem:irrational}
Let $a,q\in\Z^+$ with $(a,q)=1$, $\Lambda\in\R\setminus\Q$, $\zeta_q=e(1/q)$ and $z=e(\pm\Lambda/q)$, and consider the polynomial $R(x)=\sum_{k\in I}\zeta_{q}^{ak^{2}}x^{k} \in \Q(\zeta_{q})[x]$, which is not identically zero if $I$ contains some integer. If $S=0$, then $R(z)=0$. Now, since the $\zeta_{q}^{ak^{2}}$ are algebraic over $\Q$ and $z$ is algebraic over $\Q(\zeta_{q})$, it follows that $z$ must be algebraic over $\Q$. Consequently, \emph{if $z$ is transcendental, then $S\ne0$ for every interval $I$ containing some integer, and for arbitrary $q$}. A particular case is when $\Lambda$ is an irrational algebraic number, since then $z$ is transcendental by the Gelfond--Schneider theorem; this case is \cite[Theorem~6.5]{CRS}.
\end{remark}

\section{The case \texorpdfstring{$\Lambda \in \Z$}{Lambda in Z}}\label{sec:integer}

In this section we study the case in which no prime divides $v$, that is, $v=1$ or, in other words, $\Lambda \in \Z$. The results of the following sections act only when there exists a prime dividing $v$, so this case must be treated separately. When $q$ is odd, one could think that we are especially interested in the case $(q,\Lambda)=1$, since if they share divisors, the reduction of the modulus carried out in Section~\ref{subsec:inductive} would allow us to reduce the problem to a smaller modulus. In any case, we are not going to use this assumption because, as will be seen in the proof, it is not needed at all.

On the other hand, in the case $(q,\Lambda)=1$ and $4\mid q$, Theorem~\ref{thm:2.3} guarantees that $S=0$ for a certain interval $I$, so the analogue of Theorem~\ref{thm:6.2} that we are going to prove cannot be true in general in the even case. In turn, if $q\equiv 2\pmod{4}$ and $\Lambda$ is odd, $S$ can be reduced to a sum with odd modulus $q/2$ (see Corollary~\ref{cor:6.3}). For this reason, we will focus on the case $q$ odd, for which, as we have already said, the assumption $(q,\Lambda)=1$ is not necessary and will not play any role.

\subsection{Cancellation in pairs for even moduli}\label{subsec:pairs-even}

In this subsection we work under the physical hypotheses of \eqref{eq:S}: $q>\Lambda\in\Q_{>1}$ and $I$ is an interval of length $q/\Lambda$ with no integers at its endpoints.

In order to obtain a cancellation in pairs by means of a reflection $k\mapsto d-k$, when $q$ is odd one inverts $2a$ modulo $q$; when $q$ is even this is no longer possible. For this reason, let us see whether there can be a cancellation in pairs in this case by imposing $s\Lambda=M$ with $(s,M)=1$, and let us see whether there is some $s$ for which there exists a $d$ satisfying $f(d\pm k)-f(k)\equiv sq/2 \pmod{sq}$, where now $f(x)=sax^{2}\pm Mx$. Let $q=2m$; we distinguish two cases:
\begin{itemize}
    \item If we consider translations without reflection we obtain $f(d+k)-f(k)=sad^{2}+2sadk\pm Md$, which implies $q\mid 2ad$, so $m\mid d$. Let us write $d=cm$. On the other hand, $sad^{2}\pm Md\equiv sq/2 \pmod{sq}$, so $sac^{2}m\pm Mc\equiv s \pmod{2s}$, and thus $s\mid c$. Let us write $c=ts$, so that $d=tsq/2$. Now, $d$ must have absolute value smaller than the length of the interval, and we know that our interval has length $sq/M$, so $t<2/M$, that is, $M=1$, which implies $\Lambda\le 1$, a contradiction.
    \item On the other hand, if we look for vanishing through translations with reflection, things do not improve much. We have $f(d-k)-f(k)=-k(2sad\pm 2M)+d(sad \pm M)$, from which it follows that $sad\pm M\equiv 0\pmod{sq/2}$, but then $s$ must divide $M$, which contradicts $(s,M)=1$, unless $s=1$. This deduction leaves us only with the case $\Lambda \in \Z$, for which the cancellation in pairs is indeed achieved, as the following theorem shows.
\end{itemize}

\begin{theorem}\label{thm:2.3}
     Let $a,q\in \Z^{+}$ be coprime with $q$ even and $q>\Lambda \in \Z_{>1}$. Suppose that one of the following two conditions holds:
     \begin{enumerate}
         \item $4\mid q$ and $\Lambda$ is odd.
         \item $q\equiv 2\pmod{4}$, $\Lambda$ is even and $q/\Lambda$ is not odd.
     \end{enumerate}
     Then there exists an interval $I\subset \R$ of length $q/\Lambda$ with no integers at its endpoints such that $S=0$.
\end{theorem}

\begin{proof}
Since $\Lambda\in\Z$, we may take $s=1$ and $M=\Lambda$ in the above discussion, so that we have $ad\pm \Lambda \equiv 0 \pmod{q/2}$, so, since $(a,q)=1$, there is a unique solution $d$ modulo $q/2$ and there exists $c_{\pm}$ such that $ad\pm \Lambda=c_{\pm}q/2$. Finally, the other condition is $d(ad\pm \Lambda)\equiv q/2\pmod{q}$, which translates into $dc_{\pm}\equiv 1\pmod{2}$, that is, both $c_{\pm}$ and $d$ are odd, which makes $k\ne d-k$ for every $k\in \Z$. So, taking $I=(\frac{d}{2}-\frac{q}{2\Lambda},\frac{d}{2}+\frac{q}{2\Lambda})$, the vanishing holds for any choice of sign, as long as we can guarantee that we can take an odd $d$ and that $I$ has no integers at its endpoints. To this end, observe that if $4\mid q$ then $ad\pm \Lambda \equiv 0 \pmod{q/2}$ tells us that $\Lambda$ must be odd. On the other hand, if $q\equiv 2\pmod{4}$, then $\Lambda$ must be even. Moreover, in this last case the endpoints of $I$ can be integers, so we must ask $q/\Lambda$ not to be odd.
\end{proof}

\subsection{Odd moduli}\label{subsec:oddmoduli}

To attack this problem, we are going to proceed by means of Bézout's identity and linear disjointness, but now we have the advantage that $v=1$ is a case in which we can complete squares conveniently in order to express $f(k)$ as a parabola without linear term, which makes our task much easier. Thus, note that if $b$ is the inverse of $2a$ modulo $q$, then $f(k)\equiv a(k\pm b\Lambda)^{2}-ab^{2}\Lambda^{2}\pmod{q}$. Therefore, making the change of variable $j=k\pm b\Lambda \in \Z$ and putting $J=I\pm b\Lambda$ we see that
\begin{equation}\label{eq:6.1}
    S=e\Big(-\frac{ab^{2}\Lambda^{2}}{q}\Big)W(a,q,J), \quad \text{with}\quad W(a,q,J)=\sum_{j\in J}e\Big(\frac{aj^{2}}{q}\Big).
\end{equation}
Consequently, if $S=0$ then $W(a,q,J)=0$. We first prove the following result.

\begin{theorem}\label{thm:6.1}
    Let $a,q\in \Z^{+}$ be coprime with $q$ odd. Let $P=p^{e}\,\|\,q$ with $p$ prime and $e\ge 1$. Let $J\subset \R$ be a bounded interval with $L\ge 1$ integers. If one of the following conditions holds:
    \begin{enumerate}
        \item $e=1$ and $L\le P$,
        \item $e\ge 2$ and $L\le \varphi(P)/2$,
    \end{enumerate}
    then $W(a,q,J)\ne 0$. In particular, if $\Lambda\in \Z$ and $I\subset \R$ is a bounded interval containing some integer and such that $J=I\pm b\Lambda$ with $2ab\equiv 1 \pmod{q}$ satisfies one of the above properties, then $S\ne 0$.
\end{theorem}

\begin{proof}
Let $L\ge 2$ (the case $L=1$ is trivial) be the number of integers of $J$ and let $P=p^{e}\,\|\,q$ with $p$ prime and $e\ge 1$, so that $q=Pw$ with $w=q/P$. By Bézout, there exist $n\in \Z$ and $m\in \Z^{+}$ such that $mP+nw=1$, so that
\begin{equation}\label{eq:6.2}
    W(a,q,J)=\sum_{r\bmod{P}}A_{r}\zeta_{P}^{r}, \quad \text{with}\quad A_{r}=\sum_{\substack{j\in J\\ naj^{2}\equiv r\bmod{P}}}\zeta_{w}^{maj^{2}}\in \Q(\zeta_{w}).
\end{equation}
Next, suppose that $L\le P$, so that the $j\in J$ are distinct modulo $P$. If we assume that $W(a,q,J)=0$, we have:
\begin{itemize}
    \item If $e=1$ then, by linear disjointness, all the $A_{r}$ are equal and $g(j)=naj^{2}$ is not surjective modulo $p$, so $A_{r}=0$ for every $r\pmod{p}$. On the other hand, $naj_{1}^{2}\equiv naj_{2}^{2}\pmod{p}$ if and only if $j_{1}\equiv \pm j_{2}\pmod{p}$, so each $A_{r}$ contains at most two terms. If there is one, it obviously does not vanish and that is enough, but if $A_{r}$ contains two terms, then this sum can never vanish either, because it would have to hold that $2maj_{1}^{2}\equiv 2maj_{2}^{2}+w\pmod{2w}$ and $w$ is odd (note that this is the same as what the theorem of Lam--Leung tells us, since if a prime divides $w$, it must be $\ge 3$, while there can be at most two summands). In short, since $L\ge 2$ there are sums with at least one term. Contradiction.

    \item Now suppose that $e\ge 2$. Again, by linear disjointness, $A_{r}=A_{r+sP/p}$ for every $s\pmod{p}$ and $r\pmod{P}$. Moreover, if $j_{1}$ is a unit modulo $P$ then $naj_{1}^{2}\equiv naj_{2}^{2}\pmod{P}$ if and only if $j_{1}\equiv \pm j_{2}\pmod{P}$, and, if $A_{r}$ contains two terms, then this sum can never vanish because it would have to hold that $2maj_{1}^{2}\equiv 2maj_{2}^{2}+w\pmod{2w}$ and $w$ is odd (again this is Lam--Leung). Therefore, $A_{r}\ne 0$ whenever the class of $r$ is non-empty and $(r,p)=1$. Thus, taking $j\in J$ a unit modulo $P$ (which exists because $L\ge 2$) and $r\equiv naj^{2}\pmod{P}$, we have $A_{r+sP/p}\ne 0$ for every $s\pmod{p}$. Next, we observe that, if $naj^{2}\equiv r \pmod{P}$, then $j_{s}=j+tP/p$ with $(2anj)t\equiv s \pmod{P}$ is such that $naj_{s}^{2}\equiv r+sP/p\pmod{P}$. That is, only the integers of $J$ congruent with $\pm j_{s}$ modulo $P$ take part in the sum $A_{r+sP/p}$. Therefore, since $A_{r+sP/p}\ne 0$, $J$ must contain at least some integer congruent modulo $P$ with $\pm j_{s}$ for each $s\pmod{p}$. On the one hand, as $s$ runs over the residues modulo $p$, $t$ runs over the residues modulo $p$, so $j_{s}$ runs over $p$ distinct residues modulo $P$ lying in the class of $j$ modulo $p^{e-1}$. On the other hand, $-j_{s}$ does the same with the class of $-j$ modulo $p^{e-1}$ (and the classes of $j$ and $-j$ are all distinct modulo $P$ because $p$ is odd and $p\nmid j$), so $J$ must contain at least $p$ distinct integers distributed between these two groups: those congruent with $j$ and those congruent with $-j$ modulo $p^{e-1}$. Now, $J$ contains at most $\lceil L/p^{e-1} \rceil$ integers of each of these groups, so it must hold that $2\lceil L/p^{e-1} \rceil \ge p$. Therefore, if $L\le \varphi(P)/2$, then $W(a,q,J)\ne 0$.
\end{itemize}
Finally, the last assertion of the statement follows from \eqref{eq:6.1}.
\end{proof}

With this, let us see that we can guarantee the non-vanishing in the case $\Lambda \in \Z$ for every odd modulus $q$, independently of the number of integers in $I$.

\begin{theorem}\label{thm:6.2}
    Let $a,q\in \Z^{+}$ be coprime with $q$ odd. Let $J\subset \R$ be a bounded interval containing $L\ge 1$ integers; then $W(a,q,J)\ne 0$. In particular, if $\Lambda\in \Z$, then $S\ne 0$ for every bounded interval $I\subset \R$ containing some integer.
\end{theorem}
\begin{proof}
    By \eqref{eq:6.1}, it suffices to prove the non-vanishing of $W(a,q,J)$. To this end, we proceed by induction on $q$. If $q=1$, then obviously $W(a,q,J)\ne 0$. Next, assume that the statement holds for every modulus $w<q$, $(a,w)=1$ and every interval with some integer, and let us see that it is also satisfied for $q$. Let $P=p^{e}\,\|\,q$ with $p$ prime, $e\ge 1$, $w=q/P$ and $l=\lceil e/2 \rceil$. Let $m\in \Z^{+}$ and $n\in \Z$ be such that $mP+nw=1$ and suppose, by contradiction, that $W(a,q,J)=0$. As we have seen in the proof of Theorem~\ref{thm:6.1}, this implies that $A_{r}=A_{r+sP/p}$ for every $s\pmod{p}$ and $r\pmod{P}$. In order to reduce the sum to a smaller modulus, the idea is to obtain $A_{0}=0$, which yields a divisibility condition on $j$ and allows us to reduce the sum to a smaller modulus. To this end, we shall use the non-surjectivity of the function $g(j)=naj^{2}$ modulo $P$. If $e=1$, any $r$ not in the image of the function would be enough to obtain $A_{0}=0$. However, for $e\ge 2$, this is not enough, so we must construct $r$ ourselves. If we take $c$ a quadratic non-residue modulo $p$, then $r=nac$ cannot be in the image of $g$ by construction. Now, if we want $A_{r}=A_{0}$ we must ask $r$ to be a multiple of $P/p$. So let $r=nap^{e-1}c$. If $p\nmid j$ and $naj^{2}\equiv r\pmod{P}$, then reducing modulo $p$ we see that this cannot happen. On the other hand, if $p\mid j$, then we have $j=p^{v_{p}(j)}t$ with $p\nmid t$, so $j^{2}=p^{2v_{p}(j)}t^{2}\equiv cp^{e-1}\pmod{p^{e}}$. If $2v_{p}(j)<e-1$, dividing by $p^{2v_{p}(j)}$ and then reducing modulo $p$ we would get $p\mid t$, a contradiction. Analogously, the same would happen with $c$ if $2v_{p}(j)>e-1$. So $2v_{p}(j)=e-1$, and hence $t^{2}\equiv c\pmod{p}$, which is impossible. In short, taking $r=na p^{e-1}c$, we obtain $0=A_{r}=A_{0}$ for every $e\ge 1$. Observe that $naj^{2}\equiv 0\pmod{P}$ if and only if $p^{l}\mid j$, so writing $j=p^{l}d$, we obtain
    \begin{equation}\label{eq:6.3}
        0=A_{0}=\sum_{\substack{j\in J\\ p^{l}\mid j}} \zeta_{w}^{maj^{2}}=\sum_{d\in J'}\zeta_{w}^{map^{2l}d^{2}}, \quad \text{with } J'=J/p^{l}.
    \end{equation}
    This last sum is of the same type as the sums $W(a,q,J)$, but now with odd modulus $w<q$, $a'=map^{2l}$ (which is coprime with $w$) and interval $J'=J/p^{l}$. If $L\ge p^{l}$, then $J'\cap \Z \ne \emptyset$, which contradicts the induction hypothesis. Therefore, $L<p^{l}$. Now is when we use Theorem~\ref{thm:6.1}. If $e=1$, then $L<p^{l}=p$, so indeed $L\le P$. On the other hand, if $e\ge 2$, then $p^{l}\le p^{e-1}(p-1)/2$ because $l\le e-1$ and $(p-1)/2\ge 1$. Therefore, $W(a,q,J)\ne 0$, contradicting the assumption we started from.
\end{proof}

An immediate corollary of Theorem~\ref{thm:6.2} is the following:
\begin{corollary}\label{cor:6.3}
    Let $a,q\in \Z^{+}$ be coprime with $q\equiv 2\pmod{4}$ and let $\Lambda\in \Z$ be odd. Then $S\ne 0$ for every bounded interval $I\subset \R$ containing some integer.
\end{corollary}

\begin{proof}
Let $q=2q'$ with $q'$ odd. Since $q$ is even, $a$ is odd, so $f(k)=ak^{2}\pm \Lambda k\equiv k^2+k\equiv 0\pmod 2$ for every $k\in\Z$. Hence $e(f(k)/q)=e\big((f(k)/2)/q'\big)=e\big(\inv{2}f(k)/q'\big)$, where $\inv{2}$ is the inverse of $2$ modulo $q'$, and therefore $S$ is the sum \eqref{eq:S} with modulus $q'$, coefficient $\inv{2}a$ (coprime with $q'$) and linear coefficient $\inv 2\Lambda\in\Z$. By Theorem~\ref{thm:6.2}, $S\ne0$.
\end{proof}

\subsection{Moduli divisible by \texorpdfstring{$4$}{4}}\label{subsec:div4}

Finally, it remains to deal with the case in which $4\mid q$ and $\Lambda$ is even. Here we can also complete squares as we did before and adapt the previous proof in a certain way although, as we shall see, with some nuances. Let $\Lambda=2\Lambda'$ and $\inv{a}$ the inverse of $a$ modulo $q$; then $f(k)=ak^{2}\pm 2\Lambda'k\equiv a(k\pm \inv{a}\Lambda')^{2}-\inv{a}(\Lambda')^{2}\pmod{q}$. Therefore, if $S=0$, then
\begin{equation}\label{eq:6.4}
    0=W(a,q,J)=\sum_{j\in J}e\Big(\frac{aj^{2}}{q}\Big), \quad \text{with } J=I\pm \inv{a}\Lambda',
\end{equation}
so we shall focus on studying when $W(a,q,J)$ does not vanish. Let $P=2^{e}\,\|\,q$ with $e\ge 2$, so that $q=Pw$ with $w$ odd, and let $L$ be the number of integers in $J$. Let $n\in \Z$ and $m\in \Z^{+}$ be such that $mP+nw=1$. As before, we have
\begin{equation}\label{eq:6.5}
    W(a,q,J)=\sum_{r\bmod{P}}A_{r}\zeta_{P}^{r}, \quad \text{with}\quad A_{r}=\sum_{\substack{j\in J\\ naj^{2}\equiv r\bmod{P}}}\zeta_{w}^{maj^{2}}\in \Q(\zeta_{w}).
\end{equation}
By \eqref{eq:6.4} and linear disjointness, $A_{r}=A_{r+2^{e-1}}$ for every $r\pmod{P}$. To reach a contradiction, we must show that there exists some $r\pmod{P}$ for which $A_{r}=0$ and $A_{r+2^{e-1}}\ne 0$ or vice versa. Following the previous steps, the most natural $r$ to take is $r=0$, since $A_{0}$ corresponds to a sum of the type $W(a',w,J')$ with odd modulus which, by Theorem~\ref{thm:6.2}, we know cannot vanish as long as $J'\cap \Z\ne \emptyset$. Explicitly, if $l=\lceil e/2 \rceil$ we obtain
\begin{equation}\label{eq:6.6}
    A_{0}=\sum_{\substack{j\in J\\ 2^{l}\mid j}} \zeta_{w}^{maj^{2}}=\sum_{d\in J'}\zeta_{w}^{ma2^{2l}d^{2}}, \quad \text{with } J'=J/2^{l}.
\end{equation}
Next, let us take $s=na2^{e-1}$. If there exists $j\in J$ such that $naj^{2}\equiv s\pmod{P}$, then $j^{2}\equiv 2^{e-1}\pmod{P}$, which cannot happen if $2\nmid j$. On the other hand, if $2\mid j$ and $2v_{2}(j)\ne e-1$, then we also reach a contradiction. Therefore, the only admissible case is $2v_{2}(j)=e-1$, which cannot hold if $e$ is even. Conversely, if $e$ is odd and $v_2(j)=(e-1)/2$, then $j^2=2^{e-1}t^2$ with $t$ odd, so $j^2\equiv 2^{e-1}\pmod{2^e}$. Summing up:
\begin{equation}\label{eq:classs}
\begin{minipage}{0.85\textwidth}
if $e$ is even, the class of $s$ is empty and $A_s=0$; if $e$ is odd, $j\in J$ contributes to $A_s$ if and only if $v_2(j)=\tfrac{e-1}{2}$.
\end{minipage}
\end{equation}
Throughout the rest of this section we shall repeatedly take advantage of the fact that every odd $y$ satisfies $y^2\equiv 1\pmod 8$. The odd case requires the following lemma.

\begin{lemma}\label{lem:6.5}
Let $a, q \in \Z^+$ be coprime with $q = 2^e w$, where $e \geq 3$ and $w$ are odd. Let $k = (e-3)/2$ and let $J \subset \R$ be a bounded interval containing $L$ integers. If $J$ contains some integer $x$ with $v_2(x) = k$ (in particular, if $L\ge 2^{k+1}$), then
$W(a,q,J) \neq 0$.
\end{lemma}

\begin{proof}
Let $P = 2^e$ and let $m \in \Z^+$ and $n \in \Z$ be such that $mP + nw = 1$. Then
\[
W(a,q,J) = \sum_{r \bmod P} A_r \zeta_P^r, \qquad
A_r = \sum_{\substack{j \in J \\ naj^2 \equiv r \bmod P}} \zeta_w^{maj^2} \in \Q(\zeta_w),
\]
and, by linear disjointness, if $W(a,q,J) = 0$ then $A_r = A_{r+2^{e-1}}$ for every $r \pmod P$.

Let $c := na$. The integers $x$ with $v_2(x) = k$ are exactly those satisfying $x \equiv 2^k \pmod{2^{k+1}}$. Therefore, if $L\ge 2^{k+1} = 2^{(e-1)/2}$, then $J$ contains some integer in the class of $2^{k}$ modulo $2^{k+1}$, so it contains an integer $x_0$ with $v_2(x_0) = k$. Let us write $x_0 = 2^k y_0$ with $y_0$ odd and let $r \equiv c x_0^2 \pmod{P}$. Let us see that, for $x \in \Z$,
\[
c x^2 \equiv r \pmod{2^e} \iff v_2(x) = k.
\]
If $x = 2^k y$ with $y$ odd, then $c x^2 - r = c\, 2^{e-3}(y^2 - y_0^2)$ and, since $y^2 \equiv y_0^2 \equiv 1 \pmod 8$, we have $8 \mid y^2 - y_0^2$, so $2^e \mid cx^2 - r$. Conversely, if $cx^2 \equiv cx_0^2 \pmod{2^e}$, then $x^2 = x_0^2 + 2^e t$ for some $t \in \Z$. Since $v_2(x_0^2) = 2k = e-3 < e$, adding a multiple of $2^e$ does not change the valuation, so $v_2(x^2) = e-3$, that is, $v_2(x) = k$. Consequently,
\begin{equation}\label{eq:6.8}
    A_r = \sum_{\substack{x \in J \\ v_2(x) = k}} \zeta_w^{max^2},
\end{equation}
which is a non-empty sum, since it contains the term corresponding to $x_0$. In order to use Theorem~\ref{thm:6.2} and guarantee that $A_{r}\ne 0$, we must be able to express the condition $x\in J$, $v_{2}(x)=k$ as membership in a non-empty interval. To this end, note that the integers $x$ with $v_2(x) = k$ are exactly those of the form $x = 2^k(2i+1)$ with $i \in \Z$, so the condition $x \in J$ is equivalent to $i$ belonging to
\[
J' := \Big\{ \frac{1}{2}\big(2^{-k}t - 1\big) : t \in J \Big\},
\]
which is an interval, being the image of $J$ under a continuous increasing map. Moreover, it is non-empty since it contains the $i_0$ associated with $y_0$. This is not enough, because we must express the exponent of $\zeta_{w}$ as a square depending on the index running over the interval. Thus, if $2h\equiv 1 \pmod{w}$, we see that $max^2 \equiv ma\,2^{e-3} (2i+1)^2\equiv ma2^{e-1}(i+h)^{2}\pmod{w}$, so making the change of variable $j=i+h$, which runs over the interval $J''=J'+h$ (containing at least one integer), and writing $a' = ma2^{e-1}$, which is coprime with $w$, \eqref{eq:6.8} reduces to
\[
A_{r}=\sum_{j \in J''} \zeta_w^{a' j^2} = W(a', w, J''),
\]
which, by Theorem~\ref{thm:6.2}, is a non-zero sum.

Finally, let us see that the class of $r+2^{e-1}$ is empty. To this end, suppose that there exists $x \in \Z$ with $cx^2 \equiv r + 2^{e-1} \pmod{2^e}$. Multiplying by $c^{-1}$, which is odd, and taking into account that $c^{-1}2^{e-1} \equiv 2^{e-1} \pmod{2^e}$, we obtain
\begin{equation}\label{eq:6.9}
    x^2 \equiv x_0^2 + 2^{e-1} = 2^{e-3}(y_0^2 + 4) \pmod{2^e}.
\end{equation}
Moreover, since $y_{0}^{2}+4 \equiv 5 \pmod 8$, it is odd, so the right-hand side of \eqref{eq:6.9} has $2$-adic valuation equal to $e-3$. Therefore, $v_2(x^2) = e-3$, so $x = 2^k y$ with $y$ odd, and the congruence becomes $y^2 \equiv 5\pmod{8}$, which is impossible because $y^2 \equiv 1 \pmod 8$. Consequently, no integer belongs to the class of $r + 2^{e-1}$ and $A_{r+2^{e-1}} = 0$, thus reaching a contradiction.
\end{proof}

In particular, for $e = 3$ we have $k = 0$, so it suffices that $J$ contains some odd integer, which happens whenever $L \geq 2$. Therefore, Lemma~\ref{lem:6.5} guarantees that $W(a,q,J) \neq 0$ for $e = 3$, every $L \geq 1$ and every odd $w$. We can now prove the main result of this section.

\begin{theorem}\label{thm:6.6}
    Let $a,q\in \Z^{+}$ be coprime with $4\mid q$ and let $\Lambda\in \Z$ be even. Then $S\ne 0$ for every bounded interval $I\subset \R$ containing at least one integer.
\end{theorem}

\begin{proof}
By \eqref{eq:6.4}, it suffices to prove that $W(a,q,J)\neq0$. We keep the notation $P=2^e\,\|\,q$, $q=Pw$, $L$, $A_r$, $l$ and $s$ introduced above. The case $L=1$ is trivial, so suppose that $L\ge2$ and, by contradiction, that $W(a,q,J)=0$, so that $A_{r}=A_{r+2^{e-1}}$ for every $r\pmod{P}$.

\emph{Step 1: $e=2t$ even and $L\ge 2^{t}$.} In this case $l=t$ and $J'=J/2^{t}$. This set contains integers if and only if $J$ contains some multiple of $2^{t}$, which is guaranteed because $L\ge 2^{t}$. Then Theorem~\ref{thm:6.2} ensures that $A_{0}\ne 0$, but \eqref{eq:classs} gives $0=A_{s}=A_{0}$. Contradiction. It is important to note that this settles the case $e=2$ for every $L\ge 1$.

\emph{Step 2: $e\ge3$ odd and $L\ge 2^{k+1}$, with $k=(e-3)/2$.} This is Lemma~\ref{lem:6.5}. As observed above, this settles the case $e=3$ for every $L\ge1$.

Therefore, it only remains to consider the cases $e=2t\ge 4$ with $L<2^t$, and $e\ge 5$ odd with $L<2^{k+1}$. In both of them $L\le 2^{e-2}$, since $t\le e-2$ if $e\ge4$ and $k+1=(e-1)/2\le e-2$ if $e\ge 3$.

\emph{Step 3: the odd integers of $J$ when $e\ge4$ and $L\le 2^{e-2}$.} Since $L\le 2^{e-1}$, each class modulo $2^{e-1}$ contains at most one element of $J$. Hence, if $j\in J$ is odd and $r\equiv naj^{2}\pmod{P}$, then $naj_{1}^{2}\equiv naj^{2}\pmod{P}$ implies $j_{1}\equiv \pm j \pmod{2^{e-1}}$, so there can be at most two elements of $J$ in the sum defining $A_{r}$. Since $w$ is odd, such a sum cannot vanish (this is the same argument as in the proof of Theorem~\ref{thm:6.1}), so $A_{r}\neq0$ and therefore $A_{r+2^{e-1}}\ne 0$, that is, there must exist $x\in J$ such that $nax^{2}\equiv naj^{2}+2^{e-1}\pmod{P}$. Multiplying by $\inv{na}$ and noting that $\inv{na}\,2^{e-1}\equiv 2^{e-1}\pmod{P}$, this implies $x^{2}\equiv j^{2}+2^{e-1}\pmod{P}$, so $x$ is odd. Since $e\ge 4$, the equation $x^{2}\equiv j^{2}+2^{e-1}\pmod{P}$ has 4 ``solutions'' modulo $2^{e-1}$, namely $x\equiv j,-j,j+2^{e-2},-j+2^{e-2} \pmod{2^{e-1}}$, which give rise to 8 ``solutions'' modulo $P$. These are:
\begin{equation}\label{eq:6.7}
    x\equiv j,\ j+2^{e-1},\ -j,\ -j+2^{e-1},\ j+2^{e-2},\ j+2^{e-2}+2^{e-1},\ -j+2^{e-2},\ -j+2^{e-2}+2^{e-1} \pmod{P}.
\end{equation}
Actually, the first 4 are the solutions of $nax^{2}\equiv r\pmod{P}$, that is, the ones corresponding to the possible summands of $A_{r}$, while the last 4 are those associated with the summands of $A_{r+2^{e-1}}$, which are the ones we are interested in. In order to discard $j+2^{e-2}$ and $j+2^{e-2}+2^{e-1}$, it suffices that $L\le 2^{e-2}$ since, in that case, if there existed $x\in J$ congruent with one of them, then $2^{e-2}\le |x-j|\le L-1<2^{e-2}$. Therefore, $x+j\equiv 2^{e-2} \pmod{P}$ or $x+j\equiv 2^{e-2}+2^{e-1}=3\cdot 2^{e-2} \pmod{P}$, that is, $x+j=\lambda 2^{e-2}$ with $\lambda$ odd. Let $A$ and $B$ be the smallest and the largest integer of $J$ respectively; then $x+j\in [2A,2B]$, whose length is $2(L-1)<2^{e-1}$. Now, two odd multiples of $2^{e-2}$ are at distance at least $2^{e-1}$, so $[2A,2B]$ contains at most one odd multiple of $2^{e-2}$. Since every odd $j\in J$ (and there are such $j$ because $L\ge 2$) has a partner $x\in J$ as above, such a multiple exists; let us call it $M$. Then $x=M-j\in J$ for every odd $j\in J$, and $x\ne j$ because $v_2(M)=e-2\ge 2$ while $v_2(2j)=1$. In other words, the map $j\mapsto M-j$ has no fixed points and groups in pairs the odd integers of $J$. In particular, $N=M/2$, being the average of two integers of $J$, belongs to $J$ and $v_{2}(N)=e-3$.

\emph{Step 4: $e=2t\ge 6$ and $L<2^{t}$.} By Step 3, $N\in J$ and $v_{2}(N)=e-3\ge e/2=t$, since $e\ge 6$. As $L<2^{t}$, the interval $J$ contains a unique multiple of $2^{t}$, which is $N$, so the interval $J'$ appearing in \eqref{eq:6.6} contains a unique integer, and therefore $A_{0}\ne 0$. This contradicts $A_{0}=A_{s}=0$, which holds by \eqref{eq:classs}.

\emph{Step 5: $e=4$ and $L<4$.} It remains to cover the cases $L=2$ and $L=3$. The case $L=2$ is easily discarded, because if $J$ contains the integers $j$ and $j+1$, then $W(a,q,J)=0$ if and only if $a(2j+1)\equiv q/2\pmod{q}$, which is impossible because the left-hand side is odd while the right-hand side is even. On the other hand, let $J \cap \Z = \{j, j+1, j+2\}$ and let $W(a,q,J) = z_0 + z_1 + z_2$, with the respective order of $J\cap \Z$. Let $\alpha = z_1/z_0$ and $\beta = z_2/z_0$, which have modulus $1$ and satisfy $1 + \alpha + \beta = 0$, that is, $\beta = -(1+\alpha)$. Taking squared moduli, we obtain
\[1 = |\beta|^2 = |1+\alpha|^2 = (1+\alpha)(1+\overline{\alpha})
  = 1 + \alpha + \overline{\alpha} + |\alpha|^2 = 2 + 2\Re(\alpha),\]
so $\Re(\alpha) = -1/2$. Since $|\alpha| = 1$, it follows that $\alpha \in \{\omega, \omega^2\}$ with $\omega= e(1/3)$. Using that $1 + \omega + \omega^2 = 0$, we see that:
\begin{itemize}
  \item if $\alpha = \omega$, then $\beta = -1-\omega = \omega^2 = \alpha^2$;
  \item if $\alpha = \omega^2$, then $\beta = -1-\omega^2 = \omega = \omega^4 = \alpha^2$.
\end{itemize}
In both cases $\beta = \alpha^2$, that is, $z_2/z_0 = (z_1/z_0)^2$, which means that $z_2/z_1 = z_1/z_0$. On the other hand, computing both quotients explicitly:
\[\frac{z_1}{z_0} = e\Big(\frac{a\big((j+1)^2 - j^2\big)}{q}\Big) = e\Big(\frac{a(2j+1)}{q}\Big),\]\[\frac{z_2}{z_1} = e\Big(\frac{a\big((j+2)^2 - (j+1)^2\big)}{q}\Big) = e\Big(\frac{a(2j+3)}{q}\Big).\]
Equating them we obtain
\[e\Big(\frac{a(2j+3)}{q} - \frac{a(2j+1)}{q}\Big) = e\Big(\frac{2a}{q}\Big) = 1,\]
so $q \mid 2a$, that is, $q \mid 2$, which is impossible.

\emph{Step 6: $e\ge 5$ odd and $L<2^{k+1}$.} Since $k+1<e-2$, Step 3 applies, so $N\in J$ and $v_2(N)=e-3$. We are now in a position to compare $A_{0}$ and $A_{2^{e-1}}=A_s$ (recall that $na$ is odd, so $s\equiv 2^{e-1}\pmod P$). On the one hand, by \eqref{eq:classs}, an integer $y\in J$ contributes to $A_{2^{e-1}}$ if and only if $v_{2}(y)=(e-1)/2=k+1$, while it contributes to $A_{0}$ if and only if $v_{2}(y)\ge \lceil e/2 \rceil=(e+1)/2=k+2$, as we know from \eqref{eq:6.6}. Moreover, note that, since $L<2^{k+1}$ and $v_2(N)=e-3\ge k+1$, the only multiple of $2^{k+1}$ in $J$ is $N$. If $e=5$, then $v_{2}(N)=k+1$, so $A_{2^{e-1}}\ne 0$, while $A_{0}=0$ because there is no multiple of $2^{l}$ with $l\ge k+2$ in $J$. On the other hand, if $e\ge 7$, $v_{2}(N)\ge k+2$, so $A_{0}\ne 0$, while $A_{2^{e-1}}=0$. In both cases we contradict $A_0=A_{2^{e-1}}$, and the proof is complete.
\end{proof}

\section{The main lemma}\label{sec:mainlemma}

\begin{lemma}[Main lemma]\label{lem:8.1}
Let $a,q\in\Z^+$ be coprime, $\Lambda=u/v$ with $\gcd(u,v)=1$, $f(k)=avk^2\pm uk$, and let $P$ and $w$ be as in \eqref{eq:Pw}. Let $m,n\in\Z$ be such that $mP+nw=1$. Then, for every bounded interval $I$,
\[
S=0\iff S^*:=\sum_{k\in I}e\Big(\frac{mf(k)}{w}\Big)\zeta_P^{k}=0 .
\]
Moreover, $S^*=\sum_{k\in I}e\big((a'k^2+b'k)/w\big)\zeta_P^k$ with $a'=mav$ and $b'=\pm mu$, where $\gcd(a',w)=1$.
\end{lemma}

\begin{proof}
We have $\zeta_{vq}^{f(k)}=\zeta_w^{mf(k)}\zeta_P^{nf(k)}$. Moreover, $m$ is a unit modulo $w$ and $n$ is a unit modulo $P$. Since $\gcd(w,v)=1$ and $\gcd(a,q)=1$, also $a'=mav$ is a unit modulo $w$. Let $p\mid P$ and let $p^{e}\,\|\,P$. For $x,s\in\Z$ we have $f(x+s)-f(x)=s\big(av(2x+s)\pm u\big)$. Next, take $s=t P/p$ with $t\in\Z$. For every prime $\hat{p}\neq p$ dividing $P$, the power $\hat{p}^{v_{\hat{p}}(P)}$ divides $s$. On the other hand, for $p$ we have $v_p(s)\ge e-1$ and $p\mid v$, so $p^{e}$ divides $s\cdot av(2x+s)$. Therefore,
\begin{equation}\label{eq:8.1}
f\Big(x+t\frac Pp\Big)\equiv f(x)\pm tu\frac Pp\pmod P .
\end{equation}
On the other hand, $f(x)-f(y)=(x-y)\big(av(x+y)\pm u\big)$, so that, if $p\mid P$, then $p\mid v$ and $p\nmid u$, and hence the second factor is a unit modulo $p$ for every prime $p\mid P$ and, therefore, a unit modulo $P$. Consequently, $h(x):=nf(x)\bmod P$ defines a bijection $h:\Z/P\to\Z/P$ which, by \eqref{eq:8.1}, satisfies $h(x+tP/p)=h(x)\pm tnu\,P/p$. For $r\in\Z/P$ let
\[
A_r=\sum_{\substack{k\in I\\ h(k)\equiv r\ (P)}}\zeta_w^{mf(k)}\in\Q(\zeta_w).
\]
Then $S=\sum_{r}A_r\zeta_P^r$. Let $F(x)=A_{h(x)}$ for $x\in\Z/P$. By the bijectivity of $h$, it follows that
\[
F(x)=\sum_{\substack{k\in I\\ k\equiv x\ (P)}}\zeta_w^{mf(k)},\qquad\text{and therefore}\qquad \sum_{x\in\Z/P}F(x)\zeta_P^x=S^*.
\]
Let us write $A(r)=A_r$. For $p\mid P$, we have
\[
\big(E_p(A\circ h)\big)(x)=\frac1p\sum_{i=0}^{p-1}A\Big(h(x)\pm inu\frac Pp\Big)=\frac1p\sum_{i=0}^{p-1}A\Big(h(x)+i\frac Pp\Big)=\big((E_pA)\circ h\big)(x).
\]
Here we have used that $nu$ is a unit modulo $p$, so that $i\mapsto \pm inu$ permutes $\Z/p$, and that $A(r+iP/p)$ only depends on $i\bmod p$. By induction, we deduce that $\prod_p(I-E_p)(A\circ h)=\big(\prod_p(I-E_p)A\big)\circ h$. Applying Lemma~\ref{lem:7.1} with modulus $P$ and field $K=\Q(\zeta_w)$ we obtain
\[
S=0\iff\prod_p(I-E_p)A=0\iff\prod_p(I-E_p)F=0\iff S^*=0.\qedhere
\]
\end{proof}

\begin{corollary}\label{cor:8.2}
If $v\ge2$ and every prime dividing $q$ divides $v$, then $S=0\iff vq\mid L$.
\end{corollary}

\begin{proof}
In this case $w=1$ and $P=vq\ge2$, so that $S^*=\sum_{k=k_0}^{k_0+L-1}\zeta_P^k=\zeta_P^{k_0}(\zeta_P^L-1)/(\zeta_P-1)$, which vanishes if and only if $P\mid L$.
\end{proof}

\begin{remark}\label{rem:8.3}
Corollary~\ref{cor:8.2} gives the complete equivalence for every $q$ with $\rad(q)\mid v$ and intervals of any length. In particular, if $q=p^e$ is a power of a prime $p$ dividing $v$ and $I$ has length $q/\Lambda<q$, then $L\le q<vq$ and $S\neq0$.
\end{remark}

\section{Reduction to sums with squarefree phases}\label{sec:squarefree}

In view of the results of the previous section, the idea now is the following: Lemma~\ref{lem:8.1} allows us to reduce the vanishing of our original sum to the vanishing of a sum with a linear phase in $P$. If we manage to prove that the vanishing of this type of sums implies $vq\mid L$, as we obtained in Corollary~\ref{cor:8.2}, we shall get a contradiction with $L\le q<vq$ if $v\ge 2$ in the physical setting. To this end, we shall distinguish between $v\ge 3$ and $v=2$.

\subsection{Twist of order at least 3}\label{subsec:twist3}

In this subsection $w$ is odd, $\gcd(a,w)=1$ and $\theta$ is a $P$-th root of unity with $\gcd(w,P)=1$. We consider
\[
T=\sum_{k\in I}e\Big(\frac{ak^2}{w}\Big)\theta^k,\qquad A_r=\sum_{\substack{k\in I\\ ak^2\equiv r\ (w)}}\theta^k\quad(r\in\Z/w).
\]
By construction, $T=\sum_{r\in\Z/w}A_r\zeta_w^r$ and $A_r\in\Q(\zeta_P)$.

\begin{lemma}\label{lem:9.5}
If $w$ is odd and squarefree and $T=0$, then $A_r=0$ for every $r\in\Z/w$. In particular,
\[
\sum_{k\in I}\psi(ak^2\bmod w)\,\theta^k=\sum_{r}\psi(r)A_r=0\qquad\text{for every }\psi:\Z/w\to\C .
\]
\end{lemma}

\begin{proof}
If $w=1$, then $A_0=T=0$. Suppose $w=p_1\cdots p_t$ with $t\ge1$ and identify $\Z/w=\prod_i\F_{p_i}$. By Lemma~\ref{lem:7.1} (with modulus $w$ and field $K=\Q(\zeta_P)$) and Remark~\ref{rem:7.2}(2), the function $r\mapsto A_r$ is of the form $\sum_{i=1}^{t} h_i$, where $h_i$ does not depend on the $i$-th coordinate.

For each $i=1,\dots, t$, since $p_i$ is odd, there exists $n_i\in\F_{p_i}$ which is not of the form $a x^2$. Let $T_i$ be the operator that replaces the $i$-th coordinate of $r$ by $n_i$. The $T_i$ commute and $(I-T_i)h_i=0$, so $\prod_i(I-T_i)A=0$. Expanding the product, we see that for each $r$:
\[
0=\sum_{E\subseteq\{1,\dots,t\}}(-1)^{|E|}A_{r^{E}},
\]
where $r^E$ is obtained from $r$ by replacing the coordinates in $E$ by the $n_i$. If $E\neq\emptyset$, the congruence $ak^2\equiv r^E\pmod w$ would imply $ak^2\equiv n_i\pmod{p_i}$ for some $i$, which is impossible. Therefore, the corresponding sum is empty and $A_{r^E}=0$ for every $E\neq \emptyset$, so $A_r=0$.
\end{proof}

\begin{corollary}\label{cor:9.6}
If $w$ is odd and squarefree, $\gcd(a,w)=1$ and $b\in\Z$, then $\sum_{k\in I}e\big((ak^2+bk)/w\big)\neq0$ for every interval $I$ containing $L\ge1$ integers.
\end{corollary}

\begin{proof}
By Lemma~\ref{lem:9.4} we may assume $b=0$. If the sum vanished, Lemma~\ref{lem:9.5} with $\theta=1$ and $\psi\equiv1$ would give $L=\sum_{k\in I}1=0$.
\end{proof}

\begin{remark}\label{rem:9.7}
Corollary~\ref{cor:9.6} is the squarefree case of Theorem~\ref{thm:6.2}, which is valid for every odd $q$. We include it only to show that it gives a very short alternative proof of Theorem~\ref{thm:6.2} for odd squarefree $q$.
\end{remark}

\begin{lemma}[Symmetric arcs]\label{lem:9.8}
Let $N\ge2$, $1\le l\le N-1$, $Y'=\{c,\dots,c+l-1\}$ and $Y\subseteq\Z/N$ the set of its residues. If $-Y=Y$, then $N\mid 2c+l-1$. In that case, for each $k\in Y'$, the unique $k'\in Y'$ with $k'\equiv-k\pmod N$ is $k'=2c+l-1-k$.
\end{lemma}

\begin{proof}
Let $Y_x$ be the set of residues of $\{x,\dots,x+l-1\}$. We claim that $x$ is the unique element $y\in Y_x$ with $y-1\notin Y_x$. Indeed, if $y=x+i$ with $1\le i\le l-1$, then $y-1\in Y_x$. On the other hand, $x-1\equiv x+j$ with $0\le j\le l-1$ would require $j\equiv-1\pmod N$, that is, $j=N-1\ge l$, which is false. In other words, the starting point is unique modulo $N$. Consequently, $Y_x=Y_{x'}$ implies $x\equiv x'\pmod N$. Now, $-Y$ is the set of residues of $\{-c-l+1,\dots,-c\}$. From $-Y=Y$ it follows that $-c-l+1\equiv c\pmod{N}$, that is, $N\mid 2c+l-1$. If $k\in Y'$, then $2c+l-1-k\in Y'$ and it is congruent with $-k$ modulo $N$. Moreover, it is the unique element with this property because the elements of $Y'$ are distinct modulo $N$.
\end{proof}

With all these previous lemmas we are now in a position to prove one of the main theorems of this section.

\begin{theorem}\label{thm:9.9}
Let $p$ be an odd prime, $P\ge3$ with $p\nmid P$, $p\nmid a$, $b\in\Z$ and $\theta$ a primitive $P$-th root of unity. For every bounded interval $I$ with $L$ integers,
\[
\sum_{k\in I}e\Big(\frac{ak^2+bk}{p}\Big)\theta^k=0\iff pP\mid L .
\]
\end{theorem}

\begin{proof}
The implication ``$\Leftarrow$'' is Lemma~\ref{lem:9.3}. For ``$\Rightarrow$'', by Lemma~\ref{lem:9.4} we may assume $b=0$. Suppose that the sum vanishes. By Lemma~\ref{lem:9.5} with $w=p$, $A_r=0$ for every $r$.

\smallskip\noindent\emph{Notation.} Let $I\cap\Z=\{k_0,\dots,k_0+L-1\}$ and write $L=p\ell+R$ with $0\le R\le p-1$. For $x\in\Z/p$ let $\ell_x=\#\{k\in I:k\equiv x\pmod{p}\}$ and, if $\ell_x\ge1$, $k_x=\min\{k\in I:k\equiv x\pmod{p}\}$. Let $Y$ be the set of residues of $Y'=\{k_0,\dots,k_0+R-1\}$ modulo $p$. Then $\ell_x=\ell+1$ if $x\in Y$, and $\ell_x=\ell$ otherwise. Moreover, $k_x\in Y'$ if $x\in Y$, and $k_x\in Y''=\{k_0+R,\dots,k_0+p-1\}$ if $x\notin Y$ and $\ell\ge1$. Let $\omega=\theta^p$, which is primitive of order $P$ because $p\nmid P$. The sum over the class $x$ is
\[
G(x):=\sum_{k\in I,\ k\equiv x}\theta^k=\theta^{k_x}\frac{1-\omega^{\ell_x}}{1-\omega}\qquad\text{and}\qquad G(x)=0\iff \ell_x\equiv 0\pmod{P}.
\]
Let $\lambda_x\in\{0,\dots,P-1\}$ with $\lambda_x\equiv\ell_x\pmod P$. Then $G(x)=0$ if and only if $\lambda_x=0$.
Since $ak^2\equiv0\pmod{p}$ is equivalent to $k\equiv0\pmod{p}$, we have $0=A_0=G(0)$, so $\lambda_0=0$. Moreover,
\begin{equation}\label{eq:9.1}
G(x)+G(-x)=0\qquad \text{for every } x\in\F_p^\times.
\end{equation}
In particular, $\lambda_x\neq0$ if and only if $\lambda_{-x}\neq0$. If both are non-zero, multiplying \eqref{eq:9.1} by $1-\omega$ and applying Lemma~\ref{lem:9.2} with $c=p$, we obtain
\begin{equation}\label{eq:9.2}
\lambda_x+\lambda_{-x}=P,\quad\text{or}\quad P\text{ is even},\ \lambda_x=\lambda_{-x}\ \text{and}\ k_x-k_{-x}\equiv P/2\pmod P.
\end{equation}

\smallskip\noindent\emph{Case $R=0$.} All the $\ell_x$ are equal to $\ell$ and $\lambda_0=0$ gives $P\mid\ell$, that is, $pP\mid L$.

\smallskip\noindent\emph{Case $1\le R\le p-1$.} Let us see that this cannot happen:
\begin{itemize}
\item If $0\notin Y$, then $\ell_0=\ell$ and therefore $\ell\equiv0\pmod P$. Thus, $\lambda_x=1$ for $x\in Y$ and $\lambda_x=0$ for $x\notin Y$. Let $x\in Y$, which exists because $R\ge1$; then $x\neq0$ and $\lambda_x\neq0$, so $\lambda_{-x}\neq 0$ and $-x\in Y$. In \eqref{eq:9.2}, the first option gives $P=2$, which is false. Hence $P$ is even and $k_x-k_{-x}\equiv P/2$ for every $x\in Y$. Moreover, $-Y=Y$, since $-Y\subset Y$ and they have the same cardinality. If $R=1$, then $Y=\{x\}$ with $x\equiv-x\pmod{p}$, so $x=0$, a contradiction. Suppose now that $R\ge2$. Since $k_{x}\in Y'$, by Lemma~\ref{lem:9.8} with $N=p$, $c=k_0$, $l=R$, the unique element of $Y'$ congruent with $-k_{x}\equiv -x\pmod{p}$ is $2k_0+R-1-k_{x}$. Now, $k_{-x}\in Y'$ and $k_{-x}\equiv -x\pmod{p}$, so $k_{-x}=2k_{0}+R-1-k_{x}$. Thus, it suffices to substitute two possible values for $k_{x}$ and use \eqref{eq:9.2}, namely $k_{x}=k_0$ and $k_{x}=k_0+1$, obtaining
\[
1-R\equiv\frac P2\quad\text{and}\quad3-R\equiv\frac P2\pmod P,
\]
from which it follows that $P\mid2$, a contradiction.
\item If $0\in Y$, then $\ell_0=\ell+1$ and therefore $\ell\equiv-1\pmod P$. In particular $\ell\ge P-1\ge2$, so every class modulo $p$ contains some $k\in I$, that is, all of them are non-empty. Now $\lambda_x=0$ for $x\in Y$ and $\lambda_x=P-1$ for $x\notin Y$. Since $Y$ has $1\le R\le p-1<p$ elements and every class modulo $p$ is non-empty, it follows that $Y^c$ is non-empty. Moreover, $Y^{c}$ does not contain $0$. For $x\in Y^c$, as before, $-x\in Y^c$. The first option in \eqref{eq:9.2} gives $2P-2=P$, which is false. Hence $P$ is even, $-Y^c=Y^c$ and $k_x-k_{-x}\equiv P/2$, where now $k_x\in Y''$. Applying the same argument to $Y''$ with $c=k_0+R$ and $l=p-R\in[1,p-1]$, we reach a contradiction.
\end{itemize}
In short, we have proved that $R=0$ and $pP\mid L$.
\end{proof}

\begin{theorem}\label{thm:9.10}
Let $w$ be odd and squarefree, $P\ge3$ with $\gcd(w,P)=1$, $\gcd(a,w)=1$, $b\in\Z$ and $\theta$ a primitive $P$-th root of unity. For every bounded interval $I$ with $L$ integers,
\[
\sum_{k\in I}e\Big(\frac{ak^2+bk}{w}\Big)\theta^k=0\iff wP\mid L .
\]
\end{theorem}

\begin{proof}
The implication ``$\Leftarrow$'' is Lemma~\ref{lem:9.3}. For ``$\Rightarrow$'', we may assume $b=0$. If $w=1$, the sum is geometric with ratio $\theta\neq1$ and it vanishes if and only if $P\mid L$. If $w>1$, Lemma~\ref{lem:9.5} gives $A_r=0$ for every $r$. For each prime $p\mid w$ we take $\psi(r)=\zeta_p^{r}$ (which is well defined on $\Z/w$) and we obtain
\[
\sum_{k\in I}e\Big(\frac{ak^2}{p}\Big)\theta^k=0 .
\]
By Theorem~\ref{thm:9.9}, $pP\mid L$ for every $p\mid w$. Since the $p$ are distinct and coprime with $P$, we conclude that $wP\mid L$.
\end{proof}

\subsection{Twist of order 2}\label{subsec:twist2}

The following theorem tells us that, if an exponential sum with a twist of order $2$ vanishes, then this can only happen for the two most natural reasons: that the sum is complete, that is, that it has more summands than the modulus, or that the terms cancel in pairs.

\begin{theorem}\label{thm:9.11}
Let $w$ be odd and squarefree and $\gcd(a,w)=1$. For every bounded interval $I$ with $L$ integers and double centre $D=D(I)$,
\[
T=\sum_{k\in I}e\Big(\frac{ak^2}{w}\Big)(-1)^k=0\iff L\text{ is even and }\big(w\mid L\ \text{ or }\ w\mid D\big).
\]
Since $w$ is odd, the condition ``$L$ even and $w\mid L$'' is equivalent to $2w\mid L$.
\end{theorem}

\begin{proof}
\emph{Sufficiency.} If $2w\mid L$, we apply Lemma~\ref{lem:9.3} with $P=2$. Suppose now that $L$ is even and $w\mid D$. In that case, the map $k\mapsto D-k$ of $I\cap\Z$ has no fixed points, since $D$ is odd, and if $k\in I$ then $D-k\in I$, so it allows us to group the integers of $I$ in pairs. Moreover, note that this map changes the parity of $k$ and preserves $k^2$ modulo $w$, because $D-k\equiv-k\pmod{w}$. Therefore, the summands of $T$ cancel in pairs.

\emph{Necessity.} Suppose that $T=0$. By Lemma~\ref{lem:9.5} with $\theta=-1$, we have $A_r=0$ for every $r$. Let $\Gamma=\{\varepsilon\in(\Z/w)^\times:\varepsilon^2=1\}$. By the Chinese remainder theorem, $\Gamma\cong\{\pm1\}^s$, where $s$ is the number of primes of $w$. Moreover, since $w$ is odd and squarefree, we have $\{y\in\Z/w:\ y^2=x^2\}=\Gamma x$ for every $x\in\Z/w$.
Let $G(x)=\sum_{k\in I,\ k\equiv x\ (w)}(-1)^k$; then $A_{ax^2}=\sum_{y\in\Gamma x}G(y)$ and, by the orbit-stabilizer theorem, $|\Gamma|=|\Gamma x||\Stab_{\Gamma}(x)|$, so
\[\sum_{\varepsilon\in\Gamma}G(\varepsilon x)=|\Stab_\Gamma(x)|\,A_{ax^2}.\]
Therefore, the vanishing of all the $A_r$ is equivalent to $G_\Gamma(x):=\sum_{\varepsilon\in\Gamma}G(\varepsilon x)$ being identically zero. Taking Fourier transforms and using that $\varepsilon^{-1}=\varepsilon$, we deduce that
\begin{equation}\label{eq:9.3}
\sum_{\varepsilon\in\Gamma}\widehat G(\varepsilon t)=0\quad \text{for every }t\in\Z/w,\quad \text{with} \quad \widehat G(t)=\sum_{x\bmod{w}}G(x)\zeta_w^{tx}=\sum_{k\in I}(-1)^ke\Big(\frac{tk}{w}\Big).
\end{equation}

\emph{Step 1: $L$ is even.} For $t=0$, \eqref{eq:9.3} gives $2^s\widehat G(0)=0$, that is, $\sum_{k\in I}(-1)^k=0$. This is equivalent to $L$ being even. Moreover, note that if $w=1$ we are done. Hence, in what follows we shall assume $w>1$.

\emph{Step 2: An expression for $\widehat{G}(t)$.} For $\gamma\in\R\setminus\Z$ we have $\sum_{k=k_0}^{k_0+L-1}e(k\gamma)=e\big(\tfrac{D}{2}\gamma\big)\frac{\sin(\pi L\gamma)}{\sin(\pi\gamma)}$. If $t\in\Z$, the number $\gamma=t/w+1/2$ is not an integer because $w$ is odd. With $y=t/w$, and using that $L$ is even, we obtain
\[
\widehat G(t)=\kappa_0\,\Psi(y),\qquad \Psi(y)=e\Big(\frac{Dy}{2}\Big)\frac{\sin(\pi Ly)}{\cos(\pi y)},\qquad \kappa_0=(-1)^{L/2}e(D/4)\neq0,
\]
for every integer $t$. In turn, note that $\Psi(y)+\Psi(-y)=2i\,\Phi(y)$ with
\[
\Phi(y)=\frac{\sin(\pi Ly)\,\sin(\pi Dy)}{\cos(\pi y)}.
\]
The function $\Phi$ is even and has period $1$. Indeed, since $L$ is even and $D$ is odd, $\Phi(y+1)=\sin(\pi Ly)\cdot(-\sin(\pi Dy))/(-\cos(\pi y))=\Phi(y)$. Therefore, condition \eqref{eq:9.3} becomes
\begin{equation}\label{eq:9.4}
\sum_{\varepsilon\in\Gamma}\Phi\Big(\frac{\varepsilon t}{w}\Big)=0\qquad\text{for every }t\in\Z/w,
\end{equation}
where $\Phi$ is regarded as a function on $\R/\Z$. Observe that $\cos(\pi t/w)\neq0$, because $t/w\not\equiv\frac12\pmod1$.

\emph{Step 3: One prime.} Let $p\mid w$ and $t=w/p$. If $\varepsilon\equiv\varepsilon_p\pmod p$ with $\varepsilon_p=\pm1$, then $w\mid(\varepsilon-\varepsilon_p)w/p$, so $\varepsilon t/w\equiv\varepsilon_p/p\pmod1$. By the parity of $\Phi$, \eqref{eq:9.4} gives $2^s\Phi(1/p)=0$, that is,
\[
\sin(\pi L/p)\sin(\pi D/p)=0,\qquad\text{so}\qquad p\mid L\ \text{ or }\ p\mid D .
\]

\emph{Step 4: Contradiction.} Suppose, by contradiction, that $w\nmid L$ and $w\nmid D$. Since $w$ is squarefree, by Step~3, there exist primes $p_1,p_2\mid w$ with $p_1\nmid L$ (so $p_1\mid D$) and $p_2\nmid D$ (so $p_2\mid L$). Obviously, $p_1\neq p_2$. Let us take $t=w/p_1+w/p_2$. As in Step~3, $\varepsilon t/w\equiv\varepsilon_{1}/p_1+\varepsilon_{2}/p_2\pmod1$, and each of the four pairs of signs $(\varepsilon_1,\varepsilon_2)$ appears $2^{s-2}$ times. By the parity of $\Phi$, \eqref{eq:9.4} reduces to $\Phi(y_+)+\Phi(y_-)=0$ with $y_\pm=1/p_1\pm1/p_2$. Let us write $L=p_2L_2$ and $D=p_1D_1$. Then
\[
\sin(\pi Ly_\pm)=(-1)^{L_2}\sin(\pi L/p_1),\qquad \sin(\pi Dy_\pm)=\pm(-1)^{D_1}\sin(\pi D/p_2),
\]
and therefore
\[
\Phi(y_+)+\Phi(y_-)=(-1)^{L_2+D_1}\sin\Big(\frac{\pi L}{p_1}\Big)\sin\Big(\frac{\pi D}{p_2}\Big)\Big[\frac1{\cos(\pi y_+)}-\frac1{\cos(\pi y_-)}\Big].
\]
The two sines are non-zero. Moreover, $\cos(\pi y_-)-\cos(\pi y_+)=2\sin(\pi/p_1)\sin(\pi/p_2)\neq0$. So the expression does not vanish, a contradiction. Therefore, $w\mid L$ or $w\mid D$.
\end{proof}

\begin{remark}\label{rem:9.12}
If $w$ is prime, Step~4 is unnecessary and we recover the characterization of the prime case, that is, the cancellation by pairs when $v=2$; compare with the proof of \cite[Theorem~6.3]{CRS}. On the other hand, with a linear term $bk$, Lemma~\ref{lem:9.4} transforms the condition into: $L$ even and ($2w\mid L$ or $w\mid D(I)+2\kappa$), where $2a\kappa\equiv b\pmod w$. Again, the condition $w\mid D(I)+2\kappa$ corresponds to the cancellation in pairs, since the interval is centred, modulo $w$, at the vertex $-\kappa$ of the parabola.
\end{remark}

\subsection{Consequences}\label{subsec:consequences}

We now return to the notation of Section~\ref{subsec:notation}: $S$ is the sum \eqref{eq:Sgeneral} over an interval $I$ with $L$ integers, and $P$ and $w$ are as in \eqref{eq:Pw}.

\begin{theorem}\label{thm:11.17}
Let $a,q\in\Z^+$ be coprime, $\Lambda=u/v$ with $\gcd(u,v)=1$ and $v\ge2$. Suppose that $w$ is squarefree and that it is not simultaneously true that $v=2$ and $q$ is odd. Then, for every bounded interval $I$ with $L$ integers:
\begin{enumerate}
\item[\textup{(i)}] if $w$ is odd, $S=0$ if and only if $vq\mid L$;
\item[\textup{(ii)}] if $w$ is even and $u$ is odd, then $S=0$ if and only if $\frac{vq}{2}\mid L$, while if $w$ and $u$ are both even, then $S=0$ if and only if $vq\mid L$.
\end{enumerate}
In particular, $S\neq0$ if $1\le L<vq/2$.
\end{theorem}

\begin{proof}
First of all, let us see that we always have $P\ge3$. Indeed, if $v\ge3$ this is obvious, while if $v=2$ then the hypothesis forces $q$ to be even, so $4\mid P$. Let $m,n\in\Z$ with $mP+nw=1$. By Lemma~\ref{lem:8.1}, $S=0$ if and only if $S^*=0$, with $S^*=\sum_{k\in I}e\big((a'k^2+b'k)/w\big)\zeta_P^k$, $a'=mav$ and $b'=\pm mu$. Two cases:

(i) If $w$ is odd, Theorem~\ref{thm:9.10} gives $S^*=0$ if and only if $vq=wP\mid L$.

(ii) If $w$ is even, then $2\nmid v$ (otherwise, $2$ would divide $P$, and $(w,P)=1$), so $v\ge3$ is odd and $P$ is odd. Let us write $w=2w_0$ with $w_0$ odd and squarefree, and let us apply Bézout to obtain two integers $\gamma,\delta\in \Z$ such that $\gamma w_0+2\delta=1$. Note that $\gamma$ is odd and $\delta$ is a unit modulo $w_0$. Since $mP+nw=1$ with $w$ even, $m$ is odd. Moreover, $a$ is odd because $q$ is even, so $a'=mav$ is odd. Since $k^2\equiv k\pmod2$, we have
\[
e\Big(\frac{a'k^2+b'k}{w}\Big)=(-1)^{\gamma(a'k^2+b'k)}\,e\Big(\frac{\delta(a'k^2+b'k)}{w_0}\Big)=(-1)^{(1+b')k}\,e\Big(\frac{\delta(a'k^2+b'k)}{w_0}\Big).
\]
Hence $S^*=\sum_{k\in I}e\big(\delta(a'k^2+b'k)/w_0\big)\eta^k$ with $\eta=(-1)^{1+b'}\zeta_P$. Since $m$ is odd, $b'=\pm mu\equiv u\pmod2$. If $u$ is odd, $\eta=\zeta_P$ has order $P$. If $u$ is even, $\eta=-\zeta_P$ has order $2P$, because $P$ is odd. In both cases the order is $\ge3$ and coprime with $w_0$, so Theorem~\ref{thm:9.10} gives $S^*=0$ if and only if $w_0\,\ord(\eta)\mid L$. Since $w_0P=vq/2$, this is exactly what is claimed in the statement.
\end{proof}

\begin{theorem}[The case $v=2$, $q$ odd and squarefree]\label{thm:11.18}
Let $q$ be odd and squarefree, $\gcd(a,q)=1$ and $u$ odd. Then, for every $M\in\Z$ and $N\ge1$,
\[
\sum_{k=M+1}^{M+N}e\Big(\frac{2ak^2\pm uk}{2q}\Big)=0\iff N\text{ is even and }\Big(2q\mid N\ \text{ or }\ q\mid 2M+N+1\pm u\,\inv{2a}\Big),
\]
with $\inv{2a}$ the inverse of $2a$ modulo $q$. In particular, for a fixed length $N<2q$, the double centre $2M+N+1$ of the intervals that make the sum vanish is uniquely determined modulo $q$.
\end{theorem}

\begin{proof}
Let us take $\gamma q+2\delta=1$ with $\gamma$ odd. Since $\gamma u$ is odd and $2\delta\equiv1\pmod q$, we have
\[
e\Big(\frac{2ak^2\pm uk}{2q}\Big)=(-1)^{\gamma(2ak^2\pm uk)}e\Big(\frac{\delta(2ak^2\pm uk)}{q}\Big)=(-1)^{k}\,e\Big(\frac{ak^2\pm\delta uk}{q}\Big).
\]
We complete the square with $2a\kappa\equiv\pm\delta u$, that is, $2\kappa\equiv\pm u\,\inv{2a}\pmod q$, and we apply Lemma~\ref{lem:9.4} and Theorem~\ref{thm:9.11} to the interval of integers $\{M+1,\dots,M+N\}$, whose double centre is $2M+N+1$.
\end{proof}

Let us see explicitly how the cancellation in pairs produces vanishing sums in the physical setting of \eqref{eq:S} (that is, with $q>\Lambda\in\Q_{>1}$ and $I$ of length $q/\Lambda$ with no integers at its endpoints) when $q$ is odd: if $2\Lambda$ is odd, then there exists an interval $I$ such that the sum vanishes for any choice of the sign. Let $2\Lambda=M$ be odd and let $f(x)=2ax^{2}\pm Mx$; then we shall have cancellation in pairs in \eqref{eq:S} if $f(d-k)-f(k)\equiv q \pmod{2q}$ for every $k\in I$ and moreover $d-k\in I$ for each $k\in I$. We have $f(d-k)-f(k)=-k(4ad\pm 2M)+d(2ad\pm M)$. Therefore, this imposes the following conditions:
\begin{itemize}
    \item $2ad\pm M\equiv 0 \pmod{q}$ which, since $(2a,q)=1$, gives a unique solution $d$ modulo $q$ for each choice of the sign. Let $c_{\pm}$ be such that $2ad\pm M=c_{\pm}q$. Note that, since $M$ is odd, $c_{\pm}$ must also be odd.
    \item $d(2ad\pm M)\equiv q \pmod{2q}$, which implies $c_{\pm}d\equiv 1 \pmod{2}$, so $d$ must be odd. This makes $k\ne d-k$ for every $k\in \Z$, so $k\mapsto d-k$ is a bijection without fixed points of $\Z$.
\end{itemize}
In this way, let $d \pmod{q}$ be the unique residue obtained from the above conditions. Let $k\in I$, where $I$ has centre $b$ and length $2q/M$; then $|k-b|<q/M$, so that, in order to have $|d-k-b|<q/M$, it suffices to take $b=d/2$. In short, if $q$ is odd, $2\Lambda=M$ is odd and we take $I=(d/2-q/M,d/2+q/M)$, then $e(f(d-k))+e(f(k))=0$ for every $k\in I$, so there is cancellation in pairs and we conclude that $S=0$. Finally, it is worth stressing something fundamental, namely that $\pm M=c_{\pm}q-2ad$, that is, if we only assume that $q$ is odd and that the cancellation in pairs occurs, then it follows directly that $2\Lambda=M$ is odd.

\begin{remark}\label{rem:pairs-odd}
The existence of a vanishing interval for odd $q$ and odd $2\Lambda$ obtained above is the mechanism behind \cite[Theorem~6.1]{CRS}, where the corresponding plateau is located explicitly. The case $q\mid 2\Lambda$, in which $d\equiv 0\pmod q$ and $I=(\frac{q}{2}-\frac{q}{2\Lambda},\frac{q}{2}+\frac{q}{2\Lambda})$ produces the cancellation, is not a different one: since $1<\Lambda<q$ and $q$ is odd, $q\mid 2\Lambda$ forces $2\Lambda=q$, and it corresponds to the $0$-level plateau of \cite[Theorem~6.1]{CRS}. For arbitrary intervals, the sufficiency part of Theorem~\ref{thm:9.11} (whose proof does not use that $w$ is squarefree), combined with the reduction in the proof of Theorem~\ref{thm:11.18}, shows that cancellation in pairs is available for every odd $q$, and Theorem~\ref{thm:11.18} describes all the vanishing intervals when $q$ is squarefree.
\end{remark}

\begin{remark}\label{rem:11.19}
Let us see how the two previous theorems complete, for odd squarefree $q$, the case of an odd prime $q$ (compare with \cite[Theorem~6.3]{CRS}), in the physical setting of \eqref{eq:S}. On the one hand, if $2\Lambda$ is odd, then Theorem~\ref{thm:11.18} gives us the existence of an interval for which the vanishing occurs, namely any interval whose integers are $M+1,\dots,M+L$ (that is, $N=L$ in Theorem~\ref{thm:11.18}) with $L$ even and starting at an $M$ such that $q\mid 2M+L+1\pm u\inv{2a}$. On the other hand, if there exists an interval for which the sum vanishes, Theorem~\ref{thm:6.2} rules out $v=1$, while Theorem~\ref{thm:11.17} rules out $v\ge 3$, since $1\le L\le q<vq$. Moreover, Theorem~\ref{thm:11.18} gives us the exact position of all the intervals that make the sum vanish in this case. In particular, if $q$ is an odd prime, $S=0$ for some interval $I$ if and only if $2\Lambda$ is odd and, in that case and for each choice of the sign, the centres of two such intervals are at distance at least $q/2$.

The case $q=2$ is also covered: then $1<\Lambda<2$, so $v\ge2$ and $L\le 2$. If $v$ is even, $\rad(q)\mid v$ and Corollary~\ref{cor:8.2} would require $2v\mid L$; if $v$ is odd, $w=2$ is squarefree and Theorem~\ref{thm:11.17}(ii) would require $v\mid L$. In both cases $S\neq0$ for every interval $I$ of length $q/\Lambda$ with no integers at its endpoints.
\end{remark}

\begin{corollary}\label{cor:11.20}
Let $q\equiv2\pmod4$ with $q/2$ squarefree, $\gcd(a,q)=1$, $b$ even and $N$ odd. Then $S(a,b,q,M,N)\neq0$ for every $M\in\Z$ and any choice of sign.
\end{corollary}

\begin{proof}
Let $q=2q'$. Let us take $\gamma q'+2\delta=1$ with $\gamma$ odd. Since $a$ is odd and $b$ is even, $(-1)^{\gamma(ak^2\pm bk)}=(-1)^k$ and the sum is $\sum_{k=M+1}^{M+N}e\big(\delta(ak^2\pm bk)/q'\big)(-1)^k$, with $\delta a$ a unit modulo $q'$. If $q'=1$, then we have the alternating sum of an odd number of terms $\pm1$, which is non-zero. On the other hand, if $q'>1$, completing the square by means of Lemma~\ref{lem:9.4} and then applying Theorem~\ref{thm:9.11}, we see that the sum only vanishes if $N$ is even, which is not the case.
\end{proof}

Note that an open interval of integer length $q/b$ with no integers at its endpoints contains exactly $q/b$ integers. Hence, in the case $q\equiv 2\pmod{4}$, $b$ even, $q/b$ odd and $N=q/b$, Corollary~\ref{cor:11.20} shows that the sum does not vanish if $q/2$ is squarefree.

\subsection{\texorpdfstring{Proofs of Theorems~\ref{thmA}--\ref{thmD}}{Proofs of Theorems A-D}}\label{subsec:proofsAD}

Recall from \S\ref{subsec:classical} that, if $\gcd(A,B,Q)=1$ and $d=\gcd(A,Q)$, then
\[
S(A,B,Q,M,N)=\sum_{k=M+1}^{M+N}e\Big(\frac{(A/d)\,d\,k^2\pm Bk}{d\,(Q/d)}\Big)
\]
is the sum \eqref{eq:Sgeneral} with $a=A/d$, $q=Q/d$, $u=B$ and $v=d$ (note that $\gcd(B,d)=1$ and $\gcd(A/d,Q/d)=1$), over an interval with $L=N$ integers. In particular $vq=Q$, and the integer $w$ of \eqref{eq:Pw} is the largest divisor of $Q$ coprime with $d$.

\begin{proof}[Proof of Theorem~\ref{thmA}]
Here $d=1$, so $v=1$ and $\Lambda=b\in\Z$; this is Theorem~\ref{thm:6.2}.
\end{proof}

\begin{proof}[Proof of Theorem~\ref{thmB}]
Again $v=1$ and $\Lambda=b$. Part (1) is Corollary~\ref{cor:6.3} and Theorem~\ref{thm:6.6}, part (2) is Corollary~\ref{cor:11.20} and part (3) is Theorem~\ref{thm:2.3} with $\Lambda=b$, since an interval of length $q/b$ with no integers at its endpoints contains $\lfloor q/b\rfloor$ or $\lceil q/b\rceil$ integers. The final claim follows by combining (1), (2) and (3) with Theorem~\ref{thmA} and the observation after Corollary~\ref{cor:11.20}.
\end{proof}

\begin{proof}[Proof of Theorem~\ref{thmC}]
With the above dictionary, $v=d\ge2$, $vq=Q$ and the hypotheses on $w$ and on $(d,Q/2)$ are exactly those of Theorem~\ref{thm:11.17}, whose conclusion, with $u=B$ and $L=N$, is the statement.
\end{proof}

\begin{proof}[Proof of Theorem~\ref{thmD}]
This is Theorem~\ref{thm:11.18}.
\end{proof}

\section{Results without squarefree hypotheses}\label{sec:nonsquarefree}

The results of Section~\ref{sec:squarefree} require the part $w$ of $q$ coprime with $v$ to be squarefree. In this section we collect several methods that do not need such a hypothesis. Throughout this section, $\Lambda=u/v$ with $(u,v)=1$ and $f(k)=avk^2\pm uk$ as in \eqref{eq:Sgeneral}.

\subsection{The inductive method}\label{subsec:inductive}

Once the case of a prime modulus is understood, the natural thing is to ask whether, when $q$ is composite, there is some way to relate the vanishing of the corresponding sum with the vanishing of the sum associated with some of its prime factors. For the vanishing of our original sum to imply the vanishing of another sum of the same type, one has to use automorphisms of the corresponding field. In order not to be restricted to particular automorphisms, which would force us to impose somewhat unnatural conditions, we are going to sum directly over all the automorphisms at our disposal, what is commonly known in the literature as taking the trace.

First of all, let us explain the intuition that leads to what we shall do afterwards. If $q=pQ$ with $p$ prime, one would be tempted to turn our original sum into a sum with denominator $p$ where now $a'=a/Q$ and $\Lambda'=\Lambda/Q$, but this has the problem that $a/Q$ need not be an integer. However, imagine that we can restrict ourselves to the $k\in I$ that are multiples of $Q$; then our problems disappear because now we would have a sum with denominator $p$, $a'=aQ$ and $\Lambda'=\Lambda$. In fact, observe that the linear factor has not changed, so any condition that we have for $\Lambda$ for prime moduli could be translated into the same condition for $\Lambda$ for composite moduli. The problem is that we must be able to sieve in some way the $k\in I$ according to their divisibility by means of the application of our automorphisms, and this is achieved by sums of roots of unity of the form $\sum_{j}\zeta_p^{js}$, which detect whether $p\mid s$. With this idea in mind, we obtain the following theorem.

\begin{theorem}\label{thm:4.1}
    Let $a,q \in \Z^{+}$ with $(a,q)=1$ and $q>\Lambda = u/v \in \Q_{>1}$ with $(u,v)=1$. Let $S$ be the sum defined in \eqref{eq:S}. Suppose that $S=0$ and that there exists a prime divisor $p \mid q$ such that $p \mid u$ (if $p=2$ we also ask $4\mid q$). Then $S' = 0$, where $S'$ is an incomplete Gauss sum of the same type evaluated over the interval $I' = I/p$, with parameters $(q', a', \Lambda')$, in which the coprimality condition $(a', q') = 1$ and the length of the interval $|I'| = q'/\Lambda'$ are preserved, and which is determined by the following dichotomy:
    \begin{enumerate}
        \item If $p^{2} \mid q$, the modulus goes down by a factor $p^{2}$:
        \[
            q' = q/p^2, \quad a' = a, \quad \Lambda' = \Lambda/p.
        \]
        \item If $p$ is odd and $p \,\|\, q$ (that is, $p \mid q$ but $p^2 \nmid q$), the modulus goes down by a factor $p$:
        \[
            q' = q/p, \quad a' = ap, \quad \Lambda' = \Lambda.
        \]
    \end{enumerate}
\end{theorem}

\begin{proof}
We distinguish two cases, which correspond to the two items of the statement (first item (2) and then item (1)):
\begin{itemize}
    \item First, suppose that $q$ is squarefree and odd, $q=\prod_{i=1}^{t}p_{i}$ with $t\ge 2$. In this case, our sum $S$ lies in the field $K:=\Q(\zeta_{vq})$, so the automorphisms that we apply must be automorphisms of this field. Now, suppose that we want to reduce the sum to a sum with modulus $q/p$, where $p:=p_{1}$ is such that $p\nmid v$. Since $p$ and $vq/p$ are coprime, by Bézout's identity there exist integers $n$ and $m$ such that $np+mvq/p=1$, so dividing by $vq$ we obtain $n/(vq/p)+m/p=1/vq$, and hence $\zeta_{vq}=\zeta_{vq/p}^{n}\zeta_{p}^{m}$. If we now apply to our sum an automorphism of $K$ fixing $\zeta_{vq/p}$, we shall get something of the form $\sum_{k} \zeta_{p}^{jmf(k)}\zeta_{vq/p}^{nf(k)}$ for some $j \pmod{p}$, so that, summing over all the $j$, we are able to isolate the congruence condition modulo $p$. To this end, let us see which are the automorphisms of $K$ fixing the elements of the subfield $F:=\Q(\zeta_{vq/p})$, that is, we want to compute $\Gal(K/F)$. For this, we define $E:=\Q(\zeta_{p})$, so that $E/\Q$ and $F/\Q$ are Galois extensions and Bézout's identity guarantees that $EF=K$. Thus, resorting to Proposition~14.4.19 of \cite{DF}, we conclude that
    \begin{equation}\label{eq:4.1}
        \Gal(K/F)\cong \Gal(E/\Q) \cong (\Z/p\Z)^{\times}.
    \end{equation}
    Explicitly, the automorphisms forming $\Gal(K/F)$ are $\sigma_{j}: \zeta_{p} \mapsto \zeta_{p}^{j}$ with $j=1,\dots,p-1$. Hence, if $S=0$, then
    \begin{equation}\label{eq:4.3}
        0=\sigma_{j}(S)=\sum_{k\in I}\zeta_{p}^{jmf(k)}\zeta_{vq/p}^{nf(k)}, \quad \text{for every } j=1,\dots,p-1.
    \end{equation}
    Grouping the $f(k)$ according to their classes modulo $p$, it follows that
    \begin{equation}\label{eq:4.4}
        \sum_{r=0}^{p-1}A_{r}(\zeta_{p}^{m})^{jr}=0, \quad \text{for every } j=1,\dots,p-1, \quad \text{where} \quad A_{r}=\sum_{\substack{k\in I\\ f(k)\equiv r \pmod{p}}}\zeta_{vq/p}^{nf(k)}.
    \end{equation}
    Next, note that $A_{r}\in F$ for each $r \pmod{p}$. Hence, we would love to deduce from \eqref{eq:4.4} that $A_{r}=0$ for every $r$ by means of the following argument. We have an $F$-linear combination of primitive $p$-th roots of unity which are independent over $\Q$, so, using the linear disjointness of $E$ and $F$, it follows that they are also independent over $F$, and hence $A_{r}=0$ for every $r\pmod{p}$. However, we have $p$ $p$-th roots, not $p-1$, so they are not independent over $\Q$, and we have to work a little more.

    In this way, we take $j=1$ and define $P(x):=\sum_{r=0}^{p-1}A_{r}x^{r}\in F[x]$. Thus, we deduce that $\zeta_{p}^{m}$ is a root of $P(x)$. Moreover, $(p,m)=1$, so $\zeta_{p}^{m}$ is a primitive $p$-th root of unity, and $(p,vq/p)=1$, so $F$ and $E$ are linearly disjoint over $\Q$. Therefore, the cyclotomic polynomial of order $p$, $\Phi_{p}(x)$, divides $P(x)$. In turn, observe that $\Phi_{p}(x)$ has degree $p-1$ and $\deg(P)\le p-1$, so there exists $d\in F$ such that $P(x)=d\Phi_{p}(x)$. In this way, we conclude that $A_{0}=A_{1}=\dots=A_{p-1}$. If we now impose the condition $p\mid u$, then $f(k)\equiv avk^{2}\pmod{p}$ and, since $p\nmid av$, it follows that $f(k)$ takes exactly $(p+1)/2<p$ values modulo $p$, so that there exists $r_{0} \pmod{p}$ such that $f(k)\not \equiv r_{0}\pmod{p}$ for every $k\in I$, hence $A_{r_{0}}=0$ and the vanishing of all the $A_{r}$ follows. In particular, when $r=0$, $f(k)\equiv 0\pmod{p}$ is equivalent to $p\mid k$, so writing $k=pc$ and noting that, since $np\equiv 1\pmod{vq/p}$, $nf(pc)\equiv avpc^{2}\pm uc \pmod{vq/p}$, we have
    \begin{equation}\label{eq:4.5}
        0=A_{0}=\sum_{\substack{k\in I\\ p\mid k}}e\Big(\frac{ank^{2}\pm n\Lambda k}{q/p}\Big)=\sum_{c\in I'}e\Big(\frac{apc^{2}\pm \Lambda c}{q/p}\Big), \quad \text{with } I'=I/p.
    \end{equation}
    Observe that $(ap,q/p)=1$ and that $|I'|=\frac{q/p}{\Lambda}$, so now we have indeed managed to reduce our problem to the vanishing of a sum of type \eqref{eq:S} with modulus $q/p$.

    As can be checked by inspecting the proof, it has been crucial that $p\ge 3$, both in \eqref{eq:4.1}, in order to have automorphisms other than the trivial one, and to guarantee that $f(k)$ was not surjective modulo $p$ when $p\mid u$. Therefore, the proof works equally well if $q$ is even and squarefree, but to perform the reduction we must take an odd prime of the factorization. Analogously, the proof works in an identical way even if $q$ is not squarefree, as long as we can find an odd prime in its factorization that does not appear repeated and that satisfies all the other conditions.

    \item Now suppose that $q$ is not squarefree and let us see what happens if we want to reduce by a prime factor that appears repeated. As we shall see, this case is easier than the previous one. Let $q=p^{e}m$ with $e\ge 2$, $p$ prime, $(p,m)=1$ and $(p,v)=1$. Consider the fields $K=\Q(\zeta_{vq})$ and $F=\Q(\zeta_{vq/p})$, so that
    \begin{equation}\label{eq:4.6}
        [K:F]=\frac{\varphi(vq)}{\varphi(vq/p)}=p \quad \text{and} \quad \Gal(K/F)\cong \Z/p\Z,
    \end{equation}
    because the extension $K/F$ is Galois, since $K/\Q$ is. To see the explicit form of the automorphisms, note that each of them is given by $\sigma_{a}(\zeta_{vq})=\zeta_{vq}^{a}$ and that it must fix the elements of $F$, so $\zeta_{vq}^{p}=\zeta_{vq/p}=\sigma_{a}(\zeta_{vq/p})=\zeta_{vq}^{ap}$, which happens if and only if $a\equiv 1 \pmod{vq/p}$, so $a=1+cvq/p$ for some $c=0,1,\dots,p-1$. So, denoting the corresponding automorphisms by $\sigma_{c}$, we have $\sigma_{c}(\zeta_{vq})=\zeta_{vq}\zeta_{p}^{c}$. Therefore, if $S=0$ we obtain
    \begin{equation}\label{eq:4.7}
        0=\sum_{c=0}^{p-1}\sigma_{c}(S)=\sum_{k\in I}\zeta_{vq}^{f(k)}\sum_{c=0}^{p-1}\zeta_{p}^{cf(k)}, \quad \text{with}\quad f(k)=avk^{2}\pm uk.
    \end{equation}
    If we assume that $p\mid u$, then the condition $p\mid f(k)$ is equivalent to $p\mid k$, so that the inner sum is non-zero if and only if $p\mid k$, in which case, writing $k=pn$, we obtain
    \begin{equation}\label{eq:4.8}
        0=\sum_{\substack{k\in I\\ p\mid k}}\zeta_{vq}^{f(k)}=\sum_{n\in I'}e\Big(\frac{apn^{2}\pm \Lambda n}{q/p}\Big), \quad \text{with } I'=I/p.
    \end{equation}
    The bad part is that, although we would be interested in preserving the linear factor as it is, in this case $(ap,q/p)=p>1$, so we do not have a sum of type \eqref{eq:S} as such. However, we had required $p\mid u$, so if we define $\Lambda'=\Lambda/p$, then \eqref{eq:4.8} reduces to
    \begin{equation}\label{eq:4.9}
        \sum_{n\in I'}e\Big(\frac{an^{2}\pm \Lambda'n}{q/p^{2}}\Big)=0, \quad \text{with } I'=I/p.
    \end{equation}
    Now we do have $(a,q/p^{2})=1$ and moreover $|I'|=\frac{q}{p\Lambda}=\frac{q/p^{2}}{\Lambda'}$, so it is a sum of the same type as the ones we want to study, with the proviso that, in certain situations, it may happen that $\Lambda'>q':=q/p^{2}$, in which case $S'=0$ is only telling us that $I$ does not contain multiples of $p$.
\end{itemize}
\end{proof}

Using the previous theorem, we would like to be able to carry out an induction argument on the number of divisors of $q$ in order to show that a necessary condition for the vanishing of the sum when $\Lambda$ is rational is the one given by the prime case. However, this fails for several reasons, mainly because of the condition $p\mid u$. Moreover, if we want to reduce by a prime that is repeated in the factorization of $q$, the fact that $\Lambda$ is modified in the new sum will prevent the conditions on it from being preserved intact along the chain. In any case, Theorem~\ref{thm:4.1} is applicable in many circumstances and it can help us to establish the vanishing or not in certain situations in which $w$ is not squarefree.

\begin{example}\label{ex:4.2}
    Let us take $q=45$, $a=2$ and $\Lambda=24/7$. Here $v=7$ and $w=45$ is not squarefree, so Theorem~\ref{thm:11.17} does not apply directly. However, using Theorem~\ref{thm:4.1} with $p=3$, we see that, if the original sum vanishes, then so does the sum with $q'=5$, $a'=2$ and $\Lambda'=8/7$, which is impossible by Theorem~\ref{thm:11.17}, since now $w=5$ is squarefree and $L\le \lceil q'/\Lambda'\rceil=5<vq'/2$. Therefore, the sum with parameters $(q,a,\Lambda)=(45,2,24/7)$ does not vanish for any possible choice of the interval $I$.
\end{example}

\subsection{The theorems of Lam--Leung and Mann}\label{subsec:LLMann}

\begin{remark}\label{rem:4.3}
Another way of approaching the problem of the non-vanishing of $S$ when $\Lambda=u/v$ with $(u,v)=1$ for general $q$ is to use the theorem of Lam--Leung (see \S\ref{subsec:vanishing}). In our case, we have a sum of $vq$-th roots of unity with as many terms as integers there are in our interval $I$. Therefore, if we denote $\pmin=\min\{p \text{ prime}: p\mid vq\}$, then it suffices to ask $\lceil q/\Lambda \rceil<\pmin$, that is, $\lceil qv/u \rceil<\pmin$, in order to obtain that the sum cannot vanish.
\end{remark}

Although this last method may seem somewhat naive, let us present an example showing its usefulness.

\begin{example}\label{ex:4.4}
    Consider the case $q=325=5^{2}\cdot 13$, $a=1$ and $\Lambda=u/v$ with $u=533=13\cdot 41$ and $v=3$. If we try to approach it by means of Theorem~\ref{thm:4.1} with $p=13$, we realize that the vanishing of the original sum implies the vanishing of the sum with $q'=25$, $a'=13$ and $\Lambda'=533/3$; but $q'$ does not share factors with the numerator of $\Lambda'$, so we cannot continue with the procedure of Theorem~\ref{thm:4.1}, and $w=25$ is not squarefree. Instead, the method of Remark~\ref{rem:4.3} comes to the rescue since, for the sum with parameters $(q,a,\Lambda)=(325, 1, 533/3)$, we have $|I|=\frac{975}{533}\approx 1.829$, so it can contain at most $2$ integers, while $vq=3\cdot 5^{2} \cdot 13$, so $\pmin=3$ and, therefore, the sum cannot vanish.
\end{example}

Let us now see how far the method of Section~\ref{subsec:inductive} can go if we split $vq$ in a more general way. For this we shall use a theorem due to Mann on sums of roots of unity \cite{Mann}, which tells us the following:
\begin{theorem}[Mann]\label{thm:4.5}
Let $\sum_{i=1}^{k} a_i\zeta_i=0$ with $a_i\in\Q^*$ and $\zeta_i$ roots of unity. Suppose that this sum is irreducible, that is, without vanishing proper non-empty subsums. Then for each pair of indices $i,j\in \{1,\dots,k\}$ we have $(\zeta_{i}/\zeta_{j})^{m}=1$, where $m$ is the product of all the primes less than or equal to $k$. In other words, normalizing the sum by dividing by one of the roots $\zeta_{j}$, we obtain that the order of each $\zeta_{i}$ divides the product of the primes $\le k$.
\end{theorem}
As a consequence, for sums of $M$-th roots of unity with rational coefficients we obtain the following lemma:
\begin{lemma}\label{lem:4.6}
    Let $R\subseteq\Z/M$. If $|R|<\pmin(M)$, then $\{\zeta_{M}^{r}\}_{r\in R}$ is a $\Q$-linearly independent set.
\end{lemma}
\begin{proof}
    Suppose that there exists a non-trivial $\Q$-linear combination among $2\le K\le |R|<\pmin(M)$ elements of $\{\zeta_{M}^{r}\}_{r\in R}$. Let $U\subset R$ be the set of indices over which this sum runs, so that $|U|=K$. Without loss of generality, we may assume that this is a combination without vanishing subsums, since otherwise we could keep decreasing the number of elements until only one is left and reach a contradiction. Normalizing the sum by some $\zeta_{M}^{r_{0}}$ we obtain, by Mann's theorem, that the order of $\zeta_{M}^{r-r_{0}}$ for each $r\in U$ divides the product of the primes $\le K$; in particular, it divides a product of primes smaller than $\pmin(M)$. On the other hand, this order must also divide $M$, so it must necessarily be $1$, and hence $\zeta_{M}^{r}=\zeta_{M}^{r_{0}}$ for every $r\in U$. In this way, all the $r\in U$ coincide, but we had assumed $K\ge 2$.
\end{proof}

\begin{theorem}\label{thm:4.7}
    Let $a,q\in \Z^{+}$ with $(a,q)=1$, $q>\Lambda=u/v\in \Q_{>1}$ with $(u,v)=1$ and $S$ defined as in \eqref{eq:S}. In turn, let $M,N\in \Z^{+}$ be such that $(M,N)=1$ and $MN=vq$. On the other hand, suppose that $\lceil |I| \rceil =\lceil q/\Lambda \rceil <\pmin(M)$ and that there exists $r\pmod{M}$ whose class has $d\ge 1$ elements with $d \notin \N\langle p \text{ prime}: p\mid N \rangle$. Then $S\ne 0$ for that interval $I$.
\end{theorem}

\begin{proof}
Let $M,N\in \Z^{+}$ be such that $(M,N)=1$ and $MN=vq$, and take $K=\Q(\zeta_{vq})$, $F=\Q(\zeta_{N})$ and $E=\Q(\zeta_{M})$. Again, by Bézout's identity, there exist integers $m,n\in \Z$ such that $m/M+n/N=1/vq$, so that $mN+nM=1$ and $\zeta_{vq}=\zeta_{M}^{m}\zeta_{N}^{n}$, and hence $EF=K$. Moreover, note that $(m,M)=1$ and $(n,N)=1$. In turn, since $F/\Q$ and $E/\Q$ are Galois extensions, it follows that
\begin{equation}\label{eq:4.10}
    \Gal(K/F)\cong \Gal(E/\Q)\cong (\Z/M\Z)^{\times},
\end{equation}
analogously to \eqref{eq:4.1}. Therefore, if $\sigma_{c}\in \Gal(K/F)$ with $(c,M)=1$, then $\sigma_{c}(\zeta_{M})=\zeta_{M}^{c}$. Consequently, if $S=0$ we obtain
\begin{equation}\label{eq:4.11}
    0=\sum_{k\in I}\zeta_{N}^{nf(k)}\zeta_{M}^{cmf(k)}, \quad \text{for every } (c,M)=1.
\end{equation}
Again, grouping the $f(k)$ according to their residue modulo $M$ we have
\begin{equation}\label{eq:4.12}
    0=\sum_{r=0}^{M-1}A_{r}(\zeta_{M}^{m})^{rc} \quad \text{with}\quad A_{r}=\sum_{\substack{k\in I\\ f(k)\equiv r \pmod{M}}}\zeta_{N}^{nf(k)}.
\end{equation}
We are going to try to guarantee that $A_{r}=0$ for every $r\pmod{M}$ by using linear independence in \eqref{eq:4.12}. In this way, suppose that $S=0$ and let $\{b_{i}\}$ be a $\Q$-basis of $F$ such that $A_{r}=\sum_i c_{r,i}b_i$ with $c_{r,i}\in\Q$. On the other hand, let us define $R=\{r \pmod{M}: \text{there exists some } k\in I \text{ such that } f(k)\equiv r\pmod{M}\}$. Next, let us apply to \eqref{eq:4.12} an automorphism of $\Gal(K/F)$ sending $\zeta_{M}^{m}$ to $\zeta_{M}$. Thus, we deduce that
\begin{equation}\label{eq:4.14}
    0=\sum_i \Big(\sum_{r\in R} c_{r,i}\zeta_M^{r}\Big)b_i.
\end{equation}
Since $F$ and $E$ are linearly disjoint, $\{b_i\}$ is still linearly independent over $E$, so each sum in brackets (which belongs to $E$) must vanish. Therefore, we have
\begin{equation}\label{eq:4.15}
    \sum_{r\in R} c_{r,i}\zeta_{M}^{r}=0, \quad \text{for every } i.
\end{equation}
Therefore, since $|R|\le\lceil|I|\rceil<\pmin(M)$, combining Lemma~\ref{lem:4.6} with \eqref{eq:4.15}, it follows that $c_{r,i}=0$ for every $r\in R$, so $A_{r}=0$ for every $r \pmod{M}$. Thus, although we have not obtained any divisibility relation in the indices of the $A_{r}$ that would allow us to perform a reduction again, we can always try to reach a contradiction, which would guarantee the non-vanishing of the original sum $S$. To this end, we are going to use the theorem of Lam--Leung. Suppose that for some $r \pmod{M}$ its class has $d$ elements of the form $f(k)$ with $k\in I$. By the theorem of Lam--Leung, if $d<\pmin(N)$, or $d \notin \N\langle p \text{ prime}: p\mid N \rangle$, then the vanishing of this sum of $N$-th roots of unity leads us to a contradiction, and this is precisely our hypothesis. In particular, it suffices that there exists a residue $r \pmod{M}$ for which there is a unique $k\in I$ such that $f(k)\equiv r\pmod{M}$. Note that the condition $|R|<\pmin(M)$ is ensured by the condition $|R|\le \lceil |I| \rceil <\pmin(M)$, although at the cost of restricting even more the possible choices for the interval $I$.
\end{proof}

Note that the only requirement on $M$ and $N$ is that $(M,N)=1$ and $MN=vq$, so we are not restricted to $M\mid q$, that is, we have more freedom to choose $M$, so we can increase the size of $\pmin(M)$, which in turn makes it more likely that the hypothesis $\lceil |I| \rceil <\pmin(M)$ holds. This is useful if, for example, $q$ has very small primes compared with those of $v$.

Obviously, this result has the negative aspect that it does not guarantee the non-vanishing for every interval $I$ of length $q/\Lambda$ with no integers at its endpoints. Even so, it has other positive aspects. For instance, in Remark~\ref{rem:4.3} it was required that $\lceil |I| \rceil <\pmin(vq)=\min(\pmin(M),\pmin(N))$. Instead, in Theorem~\ref{thm:4.7} it is only required that $\lceil |I| \rceil <\pmin(M)$, which allows us to gain something when $N$ has small primes compared with those of $M$, as long as we are able to guarantee the other condition, of course.

\begin{example}\label{ex:4.8}
    Let us take $q=35$, $a=1$ and $\Lambda=29/3$, with $M=35$ and $N=3$. We have $|I|=105/29\approx 3.62$, so $I$ can contain $4$ integers. Since $4$ is not a non-negative linear combination of $\{3,5,7\}$, the theorem of Lam--Leung gives the non-vanishing directly in that case, so let us focus on an interval $I$ containing $3$ integers, for which that theorem does not apply. Theorem~\ref{thm:4.7} does give an answer. Indeed, $\lceil |I|\rceil=4<5=\pmin(M)$. On the other hand, for $k=0,1,2$ and the positive choice of sign, $f(k)=3k^2+29k$ takes the values $0,32,0$ modulo $35$, that is, there is indeed a class that is taken only once (in fact, in this case, all the classes are taken fewer than $\pmin(N)=3$ times). Therefore, we conclude that $S\ne 0$ for an interval $I$ containing only the integers $\{0,1,2\}$ and with no integers at its endpoints (the same happens if we take the negative sign in $f(k)$). Note that, since $w=35$ is squarefree, Theorem~\ref{thm:11.17} gives the non-vanishing for every interval.
\end{example}

\subsection{An approach through injectivity}\label{subsec:injectivity}

A key part of the method carried out in the previous subsection consisted in using Bézout's identity, which allowed us to split our $vq$-th root of unity into the product of two roots, and this ended up giving rise to a polynomial on which we could work. For this, note that it is not necessary to apply any automorphism; this was only needed if we wanted the $A_{r}$ to have some kind of relation with the sums we were studying, inasmuch as we were looking, on the one hand, for their vanishing and, on the other hand, for divisibility conditions on their indices and a reduction of the original modulus.

For this reason, we wondered how far one could go only by applying Bézout's identity and working with the resulting polynomial when one does not look for the vanishing of the $A_{r}$. This is identical to what we did to obtain Theorem~\ref{thm:4.7}, but there we focused on reaching a contradiction based on the vanishing of the $A_{r}$, in particular, on the non-surjectivity of $f(k)$. Instead, now we are going to try to reach a contradiction based on the non-vanishing of the $A_{r}$, in particular, when the function grouping the terms is injective. We stress this because we believe it is important to note that the change of approach does not lie in whether we apply an automorphism or not, since this does not change the argument at all. The change of approach lies in trying to reach a contradiction by means of injectivity. This is the strategy we are going to follow in this subsection.

Our aim is the following result.

\begin{theorem}\label{thm:5.8}
     Let $a,q\in \Z^{+}$ be coprime and let $\Lambda=u/v\in \Q$ with $(u,v)=1$. Let $P\mid vq$ with $P=\prod_{i=1}^{s}p_{i}^{a_{i}}$ such that $p_{i}\mid v$ for each $i$, $vq=Pw$ and $(P,w)=1$. Let $s_{i}=P/p_{i}$, $B=\sum_{i=1}^{s}s_{i}$, $\beta=\min s_{i}$ and $\alpha=B-\beta$. Let $I$ be a bounded interval containing $L$ integers and such that $L=QP+R$ with $1\le R\le P-1$. Finally, let $W:=\min\{p\mid w: p \text{ odd prime}\}$ with $W=\infty$ if $w$ is a power of $2$ or $w=1$. Suppose that $B\le P-1$. If one of the following conditions holds:
     \begin{enumerate}
         \item $1\le R\le P-1-\alpha$ and $2^{s}Q+1<W$,
         \item $\alpha+1\le R\le P-1$ and $2^{s}(Q+1)-1<W$,
     \end{enumerate}
     then $S\ne 0$.
\end{theorem}

\begin{proof}
Let us take $P\mid vq$ such that $vq=Pw$ with $(P,w)=1$, and let us use Bézout to obtain $m,n\in \Z$ such that $mP+nw=1$. Then
\begin{equation}\label{eq:5.3}
    0=S=\sum_{k\in I}e\Big(\frac{m(avk^{2}\pm uk)}{w}\Big)e\Big(\frac{n(avk^{2}\pm uk)}{P}\Big).
\end{equation}
In this way, writing $f(k)=avk^{2}\pm uk$ and $h(k)=nf(k)$, we have
\begin{equation}\label{eq:5.4}
    \sum_{r\bmod{P}}A_{r}\zeta_{P}^{r}=0 \quad \text{with} \quad A_{r}=\sum_{\substack{k\in I\\ h(k)\equiv r\bmod{P}}}\zeta_{w}^{mf(k)} \ \in \Z[\zeta_{w}].
\end{equation}
Hence $\zeta_P$ is a root of $Q(x)=\sum_{r \bmod{P}}A_{r}x^{r}$ and, if $P=\prod_{i=1}^{s}p_{i}^{a_{i}}$ and $s_{i}=P/p_{i}$, by \eqref{eq:RdBS} and Remark~\ref{rem:5.4} (equivalently, by Lemma~\ref{lem:7.1}(d)) we have
\begin{equation}\label{eq:5.5}
    A_{r}=\sum_{i=1}^{s}g_{i}(r \bmod{s_{i}}),
\end{equation}
for certain $s_i$-periodic functions $g_i$ with values in $\Z[\zeta_w]$. The question now lies in how we can use this structure of the $A_{r}$ in our favour.

Next, observe that $h(k)-h(k')=n(k-k')(av(k+k')\pm u)$. On the one hand, since each $p_{i}\mid v$, $av(k+k')\pm u$ is a unit modulo $p_{i}^{a_{i}}$ for every $i$, since $(u,v)=1$. On the other hand, since $(n,P)=1$, $n$ is also a unit modulo $p_{i}^{a_{i}}$ for each $i$, so $h(k)-h(k')\equiv 0\pmod{p_{i}^{a_{i}}}$ if and only if $k\equiv k'\pmod{p_{i}^{a_{i}}}$, and thus $h$ is injective modulo $p_{i}^{a_{i}}$ and, by the Chinese remainder theorem, it is injective modulo $P$. In fact, since it is an injective map of a finite set into itself, $h$ is bijective modulo $P$. We first deal with the case $L<P$, which illustrates the idea. If $L<P$, then each class modulo $P$ can contain at most one $k\in I$, and we obtain $A_{h(k)}\ne 0$ for every $k\in I$. On the other hand, if $\hat{k}\in \Z/P\Z$ is not congruent with any $k\in I$, then the sum defining $A_{h(\hat{k})}$ in \eqref{eq:5.4} is empty, so $A_{h(\hat{k})}=0$. Therefore, if we define the function $F:\Z/P\Z \to \Q(\zeta_{w})$ given by $F(k)=A_{h(k)}$, we have $F(k)\ne 0$ if $k$ is congruent modulo $P$ with one of the $L$ integers of $I$, and $F(k)=0$ if it is congruent with one of the remaining $P-L$. In turn, by \eqref{eq:5.5},
\begin{equation}\label{eq:5.7}
    F(k)=\sum_{i=1}^{s}G_{i}(k) \quad \text{where}\quad G_{i}(k):=g_{i}(h(k) \bmod{s_{i}}).
\end{equation}
Note that the $G_{i}$ are also $s_{i}$-periodic, since $h(k+s_{i})\equiv h(k)\pmod{s_{i}}$. That is, we have a function that is a sum of periodic functions and that, at the same time, has a very specific vanishing pattern. In order to try to reach a contradiction using these two facts, we want to translate \eqref{eq:5.7} into a somewhat more useful condition, depending only on data that we know. That is, we want to get rid of the $G_{i}$, since we do not know them explicitly; we are only interested in their periodicity. To this end, let us define the translations $T_{s_{i}}(F)(k)=F(k+s_{i})$, so that $G_{i}$ remains invariant under $T_{s_{i}}$. On the other hand, let $T$ be the composition of $T_{s_{i}}-\mathrm{Id}$ for each $i=1,\dots,s$. It is easy to check that this composition commutes, so $TG_{i}=0$ for every $i=1,\dots,s$. Therefore, using \eqref{eq:5.7} and linearity, we deduce that $TF=0$. Now we have a condition in terms of things that we know. In particular, expanding the composition we obtain
\begin{equation}\label{eq:5.8}
    TF(k)=\sum_{E\subset \{1,\dots, s\}}(-1)^{s-|E|}F(k+b), \quad \text{with}\quad b=\sum_{i\in E}s_{i}.
\end{equation}
Therefore, taking $k\in I$, if $E=\emptyset$, then $F(k)\ne 0$, so it suffices that $F(k+b)=0$ for every $E\ne \emptyset$ to reach a contradiction. To this end, note that we may assume, without loss of generality, that $I\cap \Z=\{0,\dots, L-1\}$ (if $I\cap \Z=\{k_{0},\dots, k_{0}+L-1\}$, then in the original sum we make the change of variable $t=k-k_{0}$, which only changes the linear coefficient from $\pm u$ to $2avk_{0}\pm u$, which is still coprime with $v$). Moreover, if $E\ne \emptyset$, then $1\le b\le \sum_{i=1}^{s}s_{i}$, so taking $k=L-1$ we obtain $L\le k+b\le L-1+\sum_{i=1}^{s}s_{i}\le P-1$ if $L\le P-\sum_{i=1}^{s}s_{i}$, so $F(k+b)=0$ and $TF(L-1)\ne 0$, a contradiction. Hence $S\neq 0$ whenever $L\le P-\sum_{i=1}^{s}s_{i}$.

In order to refine this argument we have to think about how to solve the problems when $L\ge P$. To this end, note that the only thing for which we needed the hypothesis $L<P$ was to guarantee that, for each $k\in I$, the class of $h(k)$ in $A_{h(k)}$ contained exclusively $k$. When $L\ge P$, the bijectivity of $h$ is preserved, so, given $\hat{k}\pmod{P}$, the class of $h(\hat{k})$ in $A_{h(\hat{k})}$ contains all the $k\in I$ congruent with $\hat{k}$ modulo $P$. Because of this, we no longer have the non-vanishing of $A_{h(k)}$ guaranteed for every $k\in I$. However, equation \eqref{eq:5.8} is still valid, so in order to reach a contradiction from it, it suffices to note that, expanding $F$, \eqref{eq:5.8} is a vanishing and non-empty sum of $M$-th roots of unity with $M=\lcm(2,w)$, so if we manage to apply the theorem of Lam--Leung to show that this vanishing cannot happen, we shall have our theorem. To this end, we have to count how many terms there are in $F(\hat{k})=A_{h(\hat{k})}$ for each $\hat{k}\pmod{P}$ or, in other words, how many $k\in I$ are congruent with $\hat{k}$ modulo $P$.

Let $L=QP+R$ with $1\le R\le P-1$ (that is, $P\nmid L$) and suppose without loss of generality that $I\cap \Z=\{0,1,\dots, L-1\}$. If $\hat{k}\in I_{1}:=\{0,1,\dots, R-1\}$, then its class modulo $P$ contains $Q+1$ integers of $I$, namely $\{\hat{k},\hat{k}+P,\dots, \hat{k}+(Q-1)P, \hat{k}+QP\}$. On the other hand, if $\hat{k}\in I_{2}:=\{R,\dots, P-1\}$, then its class contains $Q$ integers of $I$, which are $\{\hat{k},\hat{k}+P,\dots, \hat{k}+(Q-1)P\}$. If the number of terms in \eqref{eq:5.8} is even, since $2\mid M$, we shall not reach a contradiction using the theorem of Lam--Leung, so we want the number of summands to be odd. The number of summands is $\lambda(Q+1)+(2^{s}-\lambda)Q=2^{s}Q+\lambda$ for some $\lambda \in \N$, so it is odd if $\lambda$ is. Thus, the strategy is going to be to try to have $\lambda=1$ or $\lambda=2^{s}-1$.

To obtain $\lambda=1$, it suffices that the considered $\hat{k}\pmod{P}$ belongs to $I_{1}$ and all the others belong to $I_{2}$ when $E\ne \emptyset$. On the other hand, to obtain $\lambda=2^{s}-1$ it suffices that the opposite holds, that is, $\hat{k}\in I_{2}$ and all the others are in $I_{1}$ when $E\ne \emptyset$. Recall that $B=\sum_{i=1}^{s}s_{i}$, $\beta=\min s_{i}$ and $\alpha=B-\beta$. We present first the first case and afterwards the second one.

Let us take $\hat{k}=R-m \in I_{1}$, that is, with $m\in \{1,\dots, R\}$, and let $E\ne \emptyset$. We have $R-m+\beta\le \hat{k}+b\le R-m+B$. Therefore, if $m=\beta$ were possible, that is, if $\beta\le R$, the lower bound is guaranteed, while if $\beta>R$ then we take $m=R$. Thus, $\hat{k}=\max(0,R-\beta)$ ensures that $\hat{k}+b\in I_{2}$ for every $E\ne \emptyset$ if $B\le P-1$ and $R\le P-1-\alpha$. In this case, the number of summands in \eqref{eq:5.8} is $2^{s}Q+1$, so by the theorem of Lam--Leung, $2^{s}Q+1=2c+\sum_{l_{i}\mid w} c_{i}l_{i}$ with $c,c_{i}\in \N$ and the $l_{i}$ odd primes. Therefore, by parity, there exists $i_{0}$ such that $c_{i_{0}}\ge 1$. Consequently, with $W$ as in the statement, we reach a contradiction assuming that $2^{s}Q+1<W$, which is condition (1).

On the other hand, let $\hat{k}=P-m\in I_{2}$ with $m\in \{1,\dots, P-R\}$; then we want $P\le \hat{k}+b\le P+R-1$ for every $E\ne \emptyset$. We have $P-m+\beta\le \hat{k}+b\le P-m+B$, so if $\beta\le P-R$, we take $m=\beta$, while if $\beta>P-R$, then we choose $m=P-R$. In short, we choose $\hat{k}=\max(R,P-\beta)$, which satisfies what we want as long as $B\le P-1$ and $R\ge \alpha+1$. Now, in this case the number of summands in \eqref{eq:5.8} is $2^{s}(Q+1)-1$, so if $2^{s}(Q+1)-1<W$, which is condition (2), we reach a contradiction using the theorem of Lam--Leung.
\end{proof}

Finally, observe that both cases cover, respectively, the following ranges of $R$: $[1,P-1-\alpha]$ and $[\alpha+1,P-1]$. In this way, if $2\alpha\le P-1$, then the two intervals together cover the whole possible range of $R$. In particular, this happens if $\alpha=0$, as occurs, for example, in the case in which $P$ is a prime power, that is, $s=1$. In turn, for $P=p^{e}$ with $e\ge 1$, $B\le P-1$ always holds since $B=P/p\le P/2\le P-1$. On the other hand, note that if $P\mid L$ then $R=0$ and $I\cap \Z=I_{2}$, so there would be $2^{s}Q$ summands in \eqref{eq:5.8} and we would not reach a contradiction.

It is worth noting that, in this last result, two wishes that we would like to be fulfilled in order to increase the chances of success of the theorem collide. On the one hand, we would like $P$ to be as large as possible so that the conditions on $R$ are more feasible; for example, for $Q=0$, the first condition on $R$ translates directly into $1\le L\le P-1-\alpha$, so if $P$ were very large we could have this condition for free. However, one way of making $P$ grow is to add more prime factors to its definition, which increases $s$ and makes it more difficult for the condition on $Q$ to hold. Moreover, the condition $B\le P-1$ is very sensitive to the number of factors appearing in $P$.

\begin{corollary}\label{cor:5.9}
    Let $a,q\in \Z^{+}$ be coprime and let $\Lambda=u/v\in \Q$ with $(u,v)=1$. Let $P\mid vq$ with $P=\prod_{i=1}^{s}p_{i}^{a_{i}}$ such that $p_{i}\mid v$ for each $i$ and $(P,vq/P)=1$. Let $s_{i}=P/p_{i}$, $B=\sum_{i=1}^{s}s_{i}$, $\beta=\min s_{i}$ and $\alpha=B-\beta$. Finally, let $I$ be a bounded interval containing $L$ integers. If $B\le P-1$ and $1\le L\le P-1-\alpha$, then $S\ne 0$.
\end{corollary}

\begin{proof}
Since $1\le L\le P-1-\alpha<P$, we have $Q=0$ and $R=L$, so condition (1) of Theorem~\ref{thm:5.8} holds, because $2^{s}\cdot 0+1=1<W$.
\end{proof}

\begin{remark}\label{rem:5.9}
Since $P-1-\alpha=P-B+\beta-1\ge P-B$, Corollary~\ref{cor:5.9} contains the condition $L\le P-\sum_{i=1}^s s_i$ obtained in the first part of the proof of Theorem~\ref{thm:5.8} (if $B>P-1$ that condition is never satisfied).
\end{remark}

\begin{corollary}\label{cor:5.10}
    Let $a,q\in \Z^{+}$ be coprime and let $\Lambda=u/v\in \Q$ with $(u,v)=1$. Let $P=p^{e}\mid vq$ with $e\ge 1$ such that $p\mid v$, $vq=Pw$ and $(P,w)=1$. Let $I$ be a bounded interval containing $L$ integers and such that $L=QP+R$ with $1\le R\le P-1$. Finally, let $W:=\min\{\ell\mid w: \ell \text{ odd prime}\}$ with $W=\infty$ if $w$ is a power of $2$ or $w=1$. If $2Q+1<W$, then $S\ne 0$. In particular:
    \begin{enumerate}
        \item if $L<p^{v_p(q)+v_p(v)}$, then $S\neq0$;
        \item if $w=1$ or $w$ is a power of $2$, then the non-vanishing holds for every $L$ such that $P\nmid L$.
    \end{enumerate}
\end{corollary}

\begin{proof}
Here $s=1$, so $B=\beta=P/p$ and $\alpha=0$. As observed after the proof of Theorem~\ref{thm:5.8}, in this case $B\le P-1$ always holds and the ranges of $R$ in conditions (1) and (2) cover all the values $1\le R\le P-1$, while both conditions on $Q$ read $2Q+1<W$. For (1), note that $(P,w)=1$ forces $P=p^{v_p(vq)}=p^{v_p(q)+v_p(v)}$, so $L<P$ gives $Q=0$ and $2Q+1=1<W$. For (2), $W=\infty$.
\end{proof}

\begin{example}\label{ex:5.7}
    Let $q=28$, $a=1$ and $\Lambda=61/15$; then $|I|=420/61\approx 6.89$, so $L\le 7$. Taking $P=15$, we have $s_{1}=5$, $s_{2}=3$, $B=8$, $\beta=3$ and $\alpha=5$, so that $B\le P-1$ and $L\le 7\le P-1-\alpha=9$. Therefore, by Corollary~\ref{cor:5.9}, the sum with these parameters does not vanish for any possible interval $I$. Note that here $w=28$ is not squarefree.
\end{example}

\begin{example}\label{ex:5.11}
    Let $q=8$, $a=1$ and $\Lambda=17/15$, so that $|I|=120/17\approx 7.06$ and, therefore, $L\in\{7,8\}$. Taking $P=15$ we have $s_{1}=5$, $s_{2}=3$, $B=8$, $\beta=3$ and $\alpha=5$, so that $B\le P-1$ and $L\le 8\le P-1-\alpha=9$. Therefore, by Corollary~\ref{cor:5.9}, the sum with parameters $(8,1,17/15)$ does not vanish for any possible interval $I$. Here $w=8$ is not squarefree.
\end{example}

\begin{example}\label{ex:5.12}
    Let $q=77$, $a=1$ and $\Lambda=29/4$, so that $|I|=308/29\approx 10.62$ and, therefore, $L\in\{10,11\}$. Taking $p=2$, we have $P=4$, $w=77$ and $W=7$. Moreover, $Q=2$ and $R\in\{2,3\}$ in both cases, so $P\nmid L$ and $2Q+1=5<7=W$. Consequently, by Corollary~\ref{cor:5.10}, the sum with parameters $(77,1,29/4)$ does not vanish for any possible interval $I$. Similarly, for $q=15$, $a=1$ and $\Lambda=17/16$, taking $p=2$ we have $P=16$, $w=15$ and $L\le 15<16$, so Corollary~\ref{cor:5.10}(1) gives the non-vanishing for every possible interval. In these two examples $w$ is squarefree, so Theorem~\ref{thm:11.17} also applies.
\end{example}

\subsection{Consequences for classical incomplete Gauss sums}\label{subsec:classical-nonsq}

Let us translate the results of this section into the classical language of \eqref{eq:classical}. Recall from \S\ref{subsec:proofsAD} that, if $\gcd(a,b,q)=1$ and $d=(a,q)$, then $S(a,b,q,M,N)$ is the sum \eqref{eq:Sgeneral} with $a/d$, $q/d$, $u=b$ and $v=d$ in place of $a$, $q$, $u$ and $v$, over an interval with $N$ integers. In particular, $vq$ becomes $q$, the primes dividing $v$ are the primes dividing $d$, and $f(k)=ak^2\pm bk$. Since the proofs of this section only use the number of integers of the interval, the following results hold for every $M\in\Z$ and every $N\ge1$, and we may take $b\in\Z$ arbitrary. Each of them follows from the corresponding result of this section by means of this dictionary.

\begin{theorem}\label{thm:11.4}
Let $a,q\in\Z^{+}$, $b\in \Z$ with $\gcd(a,b,q)=1$ and let $M\in\Z$, $N\ge 1$ be such that $S(a,b,q,M,N)=0$ for some choice of the sign. Let $p$ be a prime with $p\mid b$ and $p\mid q$ (if $p=2$, we ask $4\mid q$). Then
\begin{equation}\label{eq:11.2}
    \widehat S=\sum_{k=\hat M+1}^{\hat M+\hat N}
    e\Big(\frac{apk^{2}\pm bk}{q/p}\Big)=0,
    \quad \text{with}\quad \hat M=\Big\lfloor\frac Mp\Big\rfloor,\quad
    \hat N=\Big\lfloor\frac{M+N}{p}\Big\rfloor-\Big\lfloor\frac Mp\Big\rfloor ,
\end{equation}
that is, the sum over the $k\in\{M+1,\dots,M+N\}$ with $k\equiv0\pmod p$ vanishes. The new parameters $(\hat q,\hat a,\hat b):=(q/p,\,ap,\,b)$ satisfy:
\begin{enumerate}
    \item If $p^{2}\mid q$, then $\gcd(\hat{q},\hat{a},\hat{b})=p$, so the sum in \eqref{eq:11.2} has parameters $(q/p^{2},a,b/p)$, which are coprime.
    \item If $p\,\|\,q$ with $p$ odd, then $\gcd(\hat{q},\hat{a},\hat{b})=1$.
\end{enumerate}
In particular, if $\hat N=1$, then $S(a,b,q,M,N)\neq0$.
\end{theorem}

\begin{proof}
Let $d=(a,q)$. Since $p\mid b$, $p\mid q$ and $\gcd(a,b,q)=1$, we have $p\nmid a$, so $p\nmid d$ and $p$ divides $q/d$, while $p\nmid v=d$. Suppose that there exists a prime $p'$ dividing $q/p$, $ap$ and $b$. If $p'\ne p$, then $p'\mid a$, $p'\mid b$ and $p'\mid q$, contradicting $\gcd(a,b,q)=1$. If instead $p'=p$, then $p\mid q/p$ if and only if $p^{2}\mid q$. Finally, $\widehat S$ is obtained from \eqref{eq:4.5} and \eqref{eq:4.8} (equivalently \eqref{eq:4.9}) in the proof of Theorem~\ref{thm:4.1}, whose arguments only use the number of integers of the interval.
\end{proof}

\begin{theorem}\label{thm:11.5}
Let $a,q\in\Z^{+}$, $b\in \Z$ with $\gcd(a,b,q)=1$, $M\in\Z$, $N\ge 1$, and let $f(k)=ak^2\pm bk$. Let $q_1,q_2\in\Z^{+}$ with $q_1q_2=q$ and $(q_1,q_2)=1$. For $r\pmod {q_1}$ let $c_r=\#\{k\in\{M+1,\dots,M+N\}: f(k)\equiv r\pmod {q_1}\}$ and $R=\{r: c_r\ge1\}$. Suppose that $|R|<\pmin(q_1)$ (it suffices that $N<\pmin(q_1)$) and that there exists $r\in R$ with $c_r\notin\N\langle p \text{ prime}: p\mid q_2\rangle$ (in particular, this holds if $c_r=1$ or $c_r<\pmin(q_2)$). Then $S(a,b,q,M,N)\neq0$.
\end{theorem}

\begin{proof}
This is Theorem~\ref{thm:4.7} with $M=q_1$ and $N=q_2$ there, since $vq=q$ in the dictionary above; in its proof, the length of the interval is only used to guarantee $|R|<\pmin(M)$.
\end{proof}

\begin{theorem}\label{thm:11.8}
Let $a,q\in\Z^{+}$, $b\in \Z$ with $\gcd(a,b,q)=1$ and $d=(a,q)$. Let $P\mid q$ with $P=\prod_{i=1}^{s}p_{i}^{a_{i}}$ such that $p_{i}\mid d$ for each $i$ and $(P,q/P)=1$. Let $s_{i}=P/p_{i}$, $B=\sum_{i=1}^{s}s_{i}$, $\beta=\min s_{i}$ and $\alpha=B-\beta$, and let $W:=\min\{p\mid q/P: p \text{ odd prime}\}$, with $W=\infty$ if $q/P$ is a power of $2$ or $q/P=1$. Let $N\ge 1$ be such that $N=QP+R$ with $1\le R\le P-1$ and suppose that $B\le P-1$. If one of the following conditions holds:
\begin{enumerate}
    \item $1\le R\le P-1-\alpha$ and $2^{s}Q+1<W$,
    \item $\alpha+1\le R\le P-1$ and $2^{s}(Q+1)-1<W$,
\end{enumerate}
then $S(a,b,q,M,N)\ne 0$ for every $M\in \Z$.
\end{theorem}

\begin{proof}
This is Theorem~\ref{thm:5.8}, since $v=d$, $vq=q$ and $w=q/P$ in the dictionary above.
\end{proof}

\begin{corollary}\label{cor:11.9}
Let $a,q\in\Z^{+}$, $b\in \Z$ with $\gcd(a,b,q)=1$ and $d=(a,q)$. Let $P\mid q$ with $P=\prod_{i=1}^{s}p_{i}^{a_{i}}$ such that $p_{i}\mid d$ for each $i$ and $(P,q/P)=1$. Let $s_{i}=P/p_{i}$, $B=\sum_{i=1}^{s}s_{i}$, $\beta=\min s_{i}$ and $\alpha=B-\beta$. If $B\le P-1$ and $1\le N\le P-1-\alpha$, then $S(a,b,q,M,N)\ne 0$ for every $M\in \Z$.
\end{corollary}

\begin{proof}
This is Corollary~\ref{cor:5.9}.
\end{proof}

\begin{corollary}\label{cor:11.10}
Let $a,q\in\Z^{+}$, $b\in \Z$ with $\gcd(a,b,q)=1$ and $d=(a,q)$. Let $p$ be a prime with $p\mid d$, let $P=p^{v_{p}(q)}$ and let $W:=\min\{\ell\mid q/P: \ell \text{ odd prime}\}$, with $W=\infty$ if $q/P$ is a power of $2$ or $q/P=1$. Let $N\ge 1$ be such that $N=QP+R$ with $1\le R\le P-1$. If $2Q+1<W$, then $S(a,b,q,M,N)\ne 0$ for every $M\in \Z$. In particular:
\begin{enumerate}
    \item if $N<p^{v_{p}(q)}$, then $S(a,b,q,M,N)\ne 0$ for every $M\in \Z$;
    \item if $q/P=1$ or $q/P$ is a power of $2$, then $S(a,b,q,M,N)\ne 0$ for every $M\in\Z$ and every $N$ such that $P\nmid N$.
\end{enumerate}
\end{corollary}

\begin{proof}
This is Corollary~\ref{cor:5.10}, since $v=d$ and $v_p(vq)=v_p(q)$ in the dictionary above.
\end{proof}

\section{An alternative approach via Ramanujan sums}\label{sec:ramanujan}

\subsection{The starting idea}\label{subsec:10.1}

Let $\Lambda=u/v$ with $(u,v)=1$ and consider $f(x)=\frac{avx^{2}\pm ux}{vq}$. The automorphisms of $\Q(\zeta_{vq})$ with $\zeta_{vq}=e(1/vq)$ are $\sigma_{m}: \zeta_{vq}\mapsto \zeta_{vq}^{m}$ with $(m,vq)=1$. Moreover, $S=\sum_{k\in I}e(f(k))$, so if $S=0$ then $\sigma_{m}(S)=\sum_{k\in I}e(mf(k))=0$. Therefore, if we sum the squared moduli of the $\sigma_{m}(S)$, we obtain
\begin{align*}0=\sum_{(m,vq)=1}|\sigma_{m}(S)|^{2}&=\sum_{(m,vq)=1}\sum_{k,j\in I}e(m(f(k)-f(j)))\\&=\varphi(vq)L+\sum_{k\ne j}c_{vq}\big((k-j)(av(k+j)\pm u)\big),\end{align*}
where $c_{vq}$ is the corresponding Ramanujan sum and $L$ is the number of integers in $I$. Therefore, if we manage to prove that the second sum is strictly positive, or simply that it cannot have size $-\varphi(vq)L$, we shall reach a contradiction and, consequently, we shall have the non-vanishing. Now, a Ramanujan sum is large when its argument shares many factors with the modulus, which makes us think that, intuitively, if we make the interval $I$ very short with respect to $q$, then this cannot happen and we shall not have cancellation. Although we have already formalized this intuition in certain circumstances, for instance by means of the theorem of Lam--Leung, trying to bound the second sum directly term by term does not seem to work, because it is very sensitive to the arithmetic of $q$ and $v$. As we shall see next, the key lies in rewriting the right-hand side as a sum of squares, which removes the problem of the signs and connects this approach with the criterion of Section~\ref{subsec:criterion}.

\subsection{The fundamental identity}\label{subsec:10.2}

Let us fix the notation of this section. Let $n=vq$, $\zeta=\zeta_{n}$ and $\tilde f(k)=avk^{2}\pm uk$, so that $f(k)=\tilde f(k)/n$ and $S=\sum_{k\in I}\zeta^{\tilde f(k)}$. For each divisor $d\mid n$ we define the \emph{counting function} and the \emph{number of collisions} modulo $d$:
\[
N_{d}(x)=\#\{k\in I:\ \tilde f(k)\equiv x\pmod d\} \quad \text{for } x\in\Z/d,
\]
and
\[C(d)=\sum_{x\bmod d}N_{d}(x)^{2}=\#\{(k,j)\in (I\cap\Z)^{2}:\ \tilde f(k)\equiv\tilde f(j)\pmod d\}.\]
We write $N_n$ for the counting function modulo $n$ itself. For $g:\Z/n\to\C$ we use the transform $\widehat g(t)=\sum_{x}g(x)\zeta^{tx}$ and the operator $\Pi=\prod_{p\mid n}(I-E_{p})$ of Section~\ref{subsec:criterion}, with $(E_{p}g)(x)=\frac1p\sum_{i=0}^{p-1}g(x+in/p)$. Grouping the summands according to the residue of $\tilde f(k)$ we obtain $S=\sum_{x\bmod{n}}N_n(x)\zeta^{x}$ and, since the $N_n(x)$ are integers,
\begin{equation}\label{eq:10.1}
\sigma_{m}(S)=\sum_{x}N_n(x)\zeta^{mx}=\widehat{N_n}(m)\qquad\text{for every }(m,n)=1 .
\end{equation}

\begin{proposition}\label{prop:10.1}
With the above notation,
\[
\sum_{(m,n)=1}|\sigma_{m}(S)|^{2}\;=\;\varphi(n)L+\sum_{k\ne j}c_{n}\big(\tilde f(k)-\tilde f(j)\big)\;=\;n\sum_{x\in\Z/n}\big(\Pi N_n(x)\big)^{2}\;=\;\sum_{d\mid n}\mu\Big(\frac nd\Big)\,d\,C(d).
\]
\end{proposition}

\begin{proof}
The first equality is the one appearing at the beginning of this section. To see the second one, we first compute the transform of $E_pg$. With the change $y=x+in/p$ and using $\zeta^{-tin/p}=\zeta_p^{-ti}$,
\[
\widehat{E_{p}g}(t)=\frac1p\sum_{i=0}^{p-1}\sum_{x}g\Big(x+i\frac np\Big)\zeta^{tx}=\widehat g(t)\cdot\frac1p\sum_{i=0}^{p-1}\zeta_{p}^{-ti}=\widehat g(t)\,\one_{p\mid t},
\]
since the geometric sum is $p$ if $p\mid t$ and $0$ otherwise. Since each factor $I-E_p$ multiplies the transform by $1-\one_{p\mid t}$, we have
\begin{equation}\label{eq:10.2}
\widehat{\Pi g}(t)=\widehat g(t)\,\one_{(t,n)=1}.
\end{equation}
On the other hand, Parseval's identity in $\Z/n$ gives
\[
\sum_{t}|\widehat g(t)|^{2}=\sum_{x,y}g(x)\overline{g(y)}\sum_{t}\zeta^{t(x-y)}=n\sum_{x}|g(x)|^{2}.
\]
Applying it to $g=\Pi N_n$ and using \eqref{eq:10.2} and \eqref{eq:10.1}:
\[
n\sum_{x\bmod{n}}|\Pi N_n(x)|^{2}=\sum_{t}|\widehat{\Pi N_n}(t)|^{2}=\sum_{(t,n)=1}|\widehat{N_n}(t)|^{2}=\sum_{(m,n)=1}|\sigma_{m}(S)|^{2}.
\]
Note that $N_n$ is real and the $E_p$ are averages, so $\Pi N_n$ is real and $|\Pi N_n|^2=(\Pi N_n)^2$. Finally, since $\sum_{e\mid g}\mu(e)$ is $1$ if $g=1$ and $0$ if $g>1$, taking $g=(m,n)$ and writing $m=em'$:
\[
c_{n}(r)=\sum_{m=0}^{n-1}\zeta^{mr}\sum_{e\mid(m,n)}\mu(e)=\sum_{e\mid n}\mu(e)\sum_{m'=0}^{n/e-1}\zeta_{n/e}^{m'r}=\sum_{d\mid n}\mu\Big(\frac nd\Big)\,d\,\one_{d\mid r}.
\]
Substituting into $\sum_{k,j}c_n(\tilde f(k)-\tilde f(j))$ and exchanging the sums, the coefficient of $\mu(n/d)\,d$ is the number of pairs $(k,j)$ with $\tilde f(k)\equiv\tilde f(j)\pmod d$, which is $C(d)$.
\end{proof}

\subsection{General consequences}\label{subsec:10.3}

\begin{corollary}\label{cor:10.2}
With the above notation:
\begin{enumerate}
    \item[\textup{(a)}] $\sum_{k\ne j}c_{n}\big(\tilde f(k)-\tilde f(j)\big)\ge-\varphi(n)L$, with equality if and only if $S=0$.
    \item[\textup{(b)}] $S\ne0$ if and only if there exists $x\in\Z/n$ with $\Pi N_n(x)\ne0$.
    \item[\textup{(c)}] The operator $\prod_{p\mid n}(\tau_{n/p}-I)$, where $(\tau_sg)(x)=g(x+s)$, has the same kernel as $\Pi$.
\end{enumerate}
\end{corollary}

\begin{proof}
(a) By Proposition~\ref{prop:10.1}, $\varphi(n)L+\sum_{k\ne j}c_n(\tilde f(k)-\tilde f(j))=\sum_{(m,n)=1}|\sigma_m(S)|^2\ge0$, and this quantity vanishes if and only if all the conjugates of $S$ vanish, that is, if and only if $S=0$.

(b) By Proposition~\ref{prop:10.1}, $\sum_{(m,n)=1}|\sigma_m(S)|^2=n\sum_x(\Pi N_n(x))^2$, which is zero if and only if $\Pi N_n\equiv0$.

(c) With the same change of variable as in the previous proof, $\widehat{\tau_{n/p}g}(t)=\zeta_p^{-t}\widehat g(t)$. Thus, $\prod_p(\tau_{n/p}-I)$ multiplies $\widehat g(t)$ by $\prod_p(\zeta_p^{-t}-1)$, which vanishes if and only if some $p\mid n$ divides $t$, while $\Pi$ multiplies it by $\one_{(t,n)=1}$. In short, both operators vanish on exactly the same functions.
\end{proof}

\begin{remark}\label{rem:10.3}
By part (b), the problem reduces to finding a single point $x$ with $\Pi N_n(x)\ne0$. By Lemma~\ref{lem:7.1}, $\Pi N_n\equiv0$ is the same vanishing condition that we used in Sections~\ref{sec:mainlemma} and~\ref{sec:squarefree} and, by part (c), it is also the one that we try to negate with the operator $T$ in Section~\ref{subsec:injectivity} (there with the modulus $P$ instead of $n$). The advantage of the quadratic form is that it allows us to use inequalities, as we shall see next.
\end{remark}

\subsection{Prime and prime power moduli}\label{subsec:10.4}

In this subsection we show that the notation introduced above helps a lot to simplify the proof of results that we already knew.

\begin{theorem}\label{thm:10.4}
Let $q=p$ be an odd prime, $(a,p)=1$ and $\Lambda\in\Z$. Then $S\ne0$ for every bounded interval $I\subset\R$ containing some integer, whatever the number $L$ of integers it contains.
\end{theorem}

\begin{proof}
Here $v=1$ and $n=p$, whose divisors are $d=1$, with $\mu(p)=-1$, and $d=p$, with $\mu(1)=1$. Since every pair collides modulo $1$, $C(1)=L^{2}$, so Proposition~\ref{prop:10.1} gives
\[
\sum_{(m,p)=1}|\sigma_{m}(S)|^{2}=p\,C(p)-L^{2}.
\]
Since $2a$ is invertible modulo $p$, completing the square, $\tilde f(k)=ak^{2}\pm\Lambda k\equiv a(k+\kappa)^{2}-a\kappa^{2}\pmod p$ for some $\kappa$. Therefore, $\tilde f$ takes values in the set $R=\{ay^{2}-a\kappa^{2}:\ y\in\F_p\}$, which has $|R|=\frac{p+1}{2}$ elements. By the Cauchy--Schwarz inequality applied to the $N_n(x)$ with $x\in R$, we have
\[
L=\sum_{x\in R}N_n(x)\le|R|^{1/2}\Big(\sum_{x\in R}N_n(x)^{2}\Big)^{1/2},\qquad\text{so}\qquad C(p)\ge\frac{L^{2}}{|R|}=\frac{2L^{2}}{p+1}.
\]
Consequently,
\[
p\,C(p)-L^{2}\ge L^{2}\Big(\frac{2p}{p+1}-1\Big)=L^{2}\,\frac{p-1}{p+1}>0,
\]
so $S\ne0$.
\end{proof}

\begin{theorem}\label{thm:10.5}
Suppose that $n=vq=p^{e}$ is a power of a prime $p$, with $e\ge1$. Then
\[
\sum_{(m,n)=1}|\sigma_{m}(S)|^{2}=p^{e-1}\big(p\,C(p^{e})-C(p^{e-1})\big)\ge0,
\]
and equality holds, that is, $S=0$, if and only if for each $y\in\Z/p^{e-1}$ the $p$ numbers $N_n(y+ip^{e-1})$, with $i=0,\dots,p-1$, are all equal. In particular, if there exists a class $y$ modulo $p^{e-1}$ with $N_{p^{e-1}}(y)>0$ and some $i$ with $N_n(y+ip^{e-1})=0$, then $S\ne0$.
\end{theorem}

\begin{proof}
The only divisors $d$ of $p^{e}$ with $\mu(p^{e}/d)\ne0$ are $d=p^{e}$, with $\mu(1)=1$, and $d=p^{e-1}$, with $\mu(p)=-1$, which gives the first equality by Proposition~\ref{prop:10.1}. Each class $y$ modulo $p^{e-1}$ has exactly $p$ lifts $y+ip^{e-1}$ modulo $p^{e}$ and $N_{p^{e-1}}(y)=\sum_{i=0}^{p-1}N_n(y+ip^{e-1})$. By the Cauchy--Schwarz inequality,
\[
\Big(\sum_{i=0}^{p-1}N_n(y+ip^{e-1})\Big)^{2}\le p\sum_{i=0}^{p-1}N_n(y+ip^{e-1})^{2},
\]
with equality if and only if the $p$ numbers $N_n(y+ip^{e-1})$ are equal. Summing over $y$ we obtain $C(p^{e-1})\le p\,C(p^{e})$, with equality if and only if there is equality for each $y$. The last claim follows from the fact that, if $N_{p^{e-1}}(y)>0$ and some $N_n(y+ip^{e-1})$ is zero, the $p$ numbers cannot all be equal.
\end{proof}

\begin{remark}\label{rem:10.6}
Theorem~\ref{thm:10.4} is an alternative proof of the prime case of Theorem~\ref{thm:6.2}, while Theorem~\ref{thm:10.5} is the quadratic version of the arguments of Sections~\ref{sec:integer} and~\ref{subsec:injectivity}: there the periodicity $A_{r}=A_{r+P/p}$ forces each class to ``split evenly'' among its lifts, and it was the lack of surjectivity of $\tilde f$ that gave us a class in which this fails. The difference is that there the $A_r$ carry as coefficients roots of unity of order coprime with $p$, while here only cardinalities of sets appear, which restricts Theorem~\ref{thm:10.5} to the case in which $n=vq$ is a prime power. When moreover $p\mid v$, we have already seen that Corollary~\ref{cor:8.2} gives directly the complete answer.
\end{remark}

\subsection{A sufficient criterion}\label{subsec:10.5}

We finish this section with a sufficient criterion for the non-vanishing of our sum. It has the advantage that it can be checked computationally more easily than the vanishing of the sum itself.

\begin{proposition}\label{prop:10.7}
If
\[
n\,C(n)>\sum_{\substack{d\mid n\\ \mu(n/d)=-1}}d\,C(d),
\]
then $S\ne0$.
\end{proposition}

\begin{proof}
Separating in Proposition~\ref{prop:10.1} the terms according to the sign of $\mu(n/d)$, we see that
\[
\sum_{(m,n)=1}|\sigma_{m}(S)|^{2}=n\,C(n)+\sum_{\substack{d\mid n,\ d<n\\ \mu(n/d)=1}}d\,C(d)-\sum_{\mu(n/d)=-1}d\,C(d)\ \ge\ n\,C(n)-\sum_{\mu(n/d)=-1}d\,C(d).
\]
If the right-hand side is positive, some conjugate $\sigma_m(S)$ is non-zero and, therefore, $S\ne0$.
\end{proof}

\section{The conjecture of Chamizo--Raboso--Santill\'an}\label{sec:crs}

\subsection{Setting}\label{subsec:12.1}

We recall the notation of \cite{CRS}. Let $\Lambda>1$, $N_0\ge1$ and $a/q$ irreducible. Let $h=q/(2\Lambda)$ and $I(x)=[xq-h,\,xq+h]$ for $x\in(0,\frac12)$. Moreover, we define
\[
c_{a/q}(k)=\begin{cases}e\big(\inv{4a}\,k^2/q\big)&q\text{ odd},\\ 0&q\text{ even},\ k+\frac q2\text{ odd},\\ \sqrt2\,e\big(\inv a\,k^2/(4q)\big)&q\text{ even},\ k+\frac q2\text{ even},\end{cases}
\qquad
S_\pm(x)=\sum_{k\in I(x)}c_{a/q}(k)\,e\Big(\pm\frac{N_0\Lambda k}{q}\Big),
\]
where $\inv{4a}$ and $\inv a$ are inverses modulo $q$. In turn, we say that a point $x$ is \emph{nonsingular} if the endpoints of $I(x)$ are not integers ($q$ odd), or if the endpoints plus $q/2$ are not even integers ($q$ even). On the other hand, we say that there is \emph{fragmentation} if $\Lambda>q$ ($q$ odd) or $\Lambda>q/2$ ($q$ even). Let $p(x)$ be the density function defined in \cite[Section~3]{CRS}, which is continuous on $[0,\frac12]$, and let us call \emph{plateau} a maximal subinterval of $[0,\frac12]$, of positive length, on which $p$ is constant. We shall use:
\begin{itemize}
\item \cite[Proposition~3.2]{CRS}: if $x$ is nonsingular, $p$ is constant in a neighbourhood of $x$ if and only if $S_+(x)=0$ or $S_-(x)=0$.
\item \cite[Theorem~6.1]{CRS}: if there is no fragmentation and $2N_0\Lambda$ is an odd integer, there exists a plateau.
\end{itemize}

\begin{conjecture}[{\cite[Conjecture~6.2]{CRS}}]\label{conj:12.1}
If there is no fragmentation and $\Lambda\in\Q$, there exists a plateau if and only if $2N_0\Lambda$ is an odd integer. Moreover, it is unique.
\end{conjecture}

\subsection{Rewriting \texorpdfstring{$S_\pm$}{S+-}}\label{subsec:12.2}

\begin{lemma}\label{lem:12.2}
Suppose that there is no fragmentation.
\begin{enumerate}
\item[\textup{(a)}] If $q$ is odd, $I(x)$ contains $L$ integers, with $1\le L\le q$, and
\[
S_\pm(x)=\sum_{k\in I(x)}e\Big(\frac{\tilde a k^2\pm N_0\Lambda k}{q}\Big),\qquad\tilde a=\inv{4a}.
\]
\item[\textup{(b)}] If $q$ is even, $J(x)=\{j\in\Z:\ q/2+2j\in I(x)\}$ is the set of integers of an interval and it has $L'$ elements, with $1\le L'\le q/2$. Moreover,
\[
S_\pm(x)=\sqrt2\,e\Big(\frac{\inv a q}{16}\pm\frac{N_0\Lambda}{2}\Big)\sum_{j\in J(x)}e\Big(\frac{\inv a\,j^2+b_\pm j}{q}\Big),\qquad b_\pm=\frac q2\pm2N_0\Lambda .
\]
\end{enumerate}
\end{lemma}

\begin{proof}
(a) This is immediate from the definitions.

(b) $k+q/2$ is even if and only if $k=q/2+2j$ with $j\in\Z$, so $j$ runs over $J(x)$, which is the set of integers of an interval of length $q/(2\Lambda)<q/2$. Therefore, $L'\le\lfloor q/(2\Lambda)\rfloor+1\le q/2$. Since $q/\Lambda>2$, the interval $I(x)$ contains at least two consecutive integers and, therefore, one of each parity, so $J(x)\neq\emptyset$. Finally,
\[
\frac{\inv a(q/2+2j)^2}{4q}=\frac{\inv aq}{16}+\frac{\inv a j}{2}+\frac{\inv a j^2}{q}
\]
and $e(\inv a j/2)=(-1)^j=e\big(\tfrac q2 j/q\big)$, because $\inv a$ is odd. Adding the term $\pm N_0\Lambda(q/2+2j)/q$ we obtain the formula.
\end{proof}

Thus, for odd $q$, $S_\pm(x)$ is the sum \eqref{eq:Sgeneral} with $(a,u,v)=(\tilde a,\pm u,v)$, where $N_0\Lambda=u/v$. For even $q$, it is (up to a non-zero factor) the sum \eqref{eq:Sgeneral} with modulus $q$, $a=\inv a$ and $\frac uv=b_\pm$. If $2N_0\Lambda=u'/v'$, then $b_\pm=(v'q/2\pm u')/v'$ with $\gcd(v'q/2\pm u',v')=1$.

\subsection{Non-existence of plateaux}\label{subsec:12.3}

\begin{theorem}\label{thm:12.3}
Suppose that there is no fragmentation, that $\Lambda\in\Q$ and that $2N_0\Lambda$ is not an odd integer. Let $v$ be the denominator of $N_0\Lambda$ if $q$ is odd and that of $2N_0\Lambda$ if $q$ is even. If $v=1$, or if the part $w$ of $q$ coprime with $v$ (see \eqref{eq:Pw}) is squarefree, then there are no plateaux.
\end{theorem}

\begin{proof}
By \cite[Proposition~3.2]{CRS}, and since a plateau has an interior with infinitely many nonsingular points, it suffices to prove that $S_+(x)\neq0$ and $S_-(x)\neq0$ for every nonsingular $x$.

\emph{Case $q$ odd.} Since $2N_0\Lambda$ is not an odd integer, $v\neq2$. If $v=1$, the sum of Lemma~\ref{lem:12.2}(a) is an incomplete Gauss sum with integer linear coefficient, which does not vanish by Theorem~\ref{thm:6.2}. If $v\ge3$ and $w$ is squarefree, Theorem~\ref{thm:11.17} requires $vq\mid L$ for the vanishing, which is impossible because $1\le L\le q<vq$.

\emph{Case $q$ even.} If $v=1$, then $2N_0\Lambda$ is an even integer and $b_\pm$ is an integer. If $q\equiv2\pmod4$, $b_\pm$ is odd and Corollary~\ref{cor:6.3} gives the non-vanishing. If $4\mid q$, $b_\pm$ is even and Theorem~\ref{thm:6.6} applies. If $v\ge2$ and $w$ is squarefree, Theorem~\ref{thm:11.17} with $q$ even requires $\frac{vq}2\mid L'$, which is impossible because $1\le L'\le q/2<vq/2$.
\end{proof}

\subsection{Uniqueness}\label{subsec:12.4}

\begin{theorem}\label{thm:12.4}
Suppose that there is no fragmentation, that $2N_0\Lambda$ is an odd integer and that $q$ is odd and squarefree, or $q\equiv2\pmod4$ with $q/2$ squarefree. Then there is exactly one plateau.
\end{theorem}

\begin{proof}
The existence is \cite[Theorem~6.1]{CRS}. For the uniqueness we distinguish according to the parity of $q$. Let $x\in (0,\frac{1}{2})$ be arbitrary.

\emph{$q$ odd.} Let $N_0\Lambda=u/2$ with $u$ odd and let us take $\gamma q+2\delta=1$ with $\gamma$ odd. By Lemma~\ref{lem:12.2}(a) and, since $e(\pm uk/2q)=(-1)^ke(\pm\delta uk/q)$, we have
\[
S_\pm(x)=\sum_{k\in I(x)}e\Big(\frac{\tilde ak^2\pm\delta uk}{q}\Big)(-1)^k .
\]
Let $\kappa$ be such that $2\tilde a\kappa\equiv\delta u\pmod q$. By Lemma~\ref{lem:9.4} and Theorem~\ref{thm:9.11}, $S_\pm(x)=0$ if and only if $L$ is even and ($2q\mid L$ or $q\mid D(x)\pm2\kappa$), where $D(x)=D(I(x))$ is the double centre of $I(x)$. Since $L\le q$, it cannot happen that $2q\mid L$. Moreover, $L$ is even if and only if $D(x)$ is odd. Thus,
\[
S_\pm(x)=0\iff D(x)\ \text{is odd and}\ D(x)\equiv\mp2\kappa\pmod q .
\]
Now,
\[
D(x)=\lceil xq-h\rceil+\lfloor xq+h\rfloor,
\]
which is a non-decreasing function of $x$. In turn, for every $x$ we have $|D(x)-2xq|<1$, so $D(x)\in\{0,1,\dots,q\}$. Therefore, if $2\kappa\equiv0$, the only admissible value is $D=q$. Otherwise, the residues $\pm2\kappa$ have representatives $\rho$ and $q-\rho$ in $[1,q-1]$ and exactly one of them is odd. In short, in all cases there exists at most one value $D^*$ such that
\[
\{x\in (0,\tfrac12):\ S_+(x)S_-(x)=0\}=\{x\in(0,\tfrac12):D(x)=D^*\}=:I^{*},
\]
where $I^{*}$ is an interval.

\emph{$q\equiv2\pmod4$.} Let $q=2q_0$ and $u'=2N_0\Lambda$ (odd). Then $b_\pm=q_0\pm u'$ is even and, if $\gamma q_0+2\delta=1$, we have $(-1)^{\gamma(\inv aj^2+b_\pm j)}=(-1)^j$. By Lemma~\ref{lem:12.2}(b), $S_\pm(x)$ is a non-zero multiple of $\sum_{j\in J(x)}e\big((\delta\inv aj^2\pm\delta u'j)/q_0\big)(-1)^j$. Arguing as before with $L'\le q_0$ and
\[
D_J(x)=\Big\lceil\frac{xq-h-q_0}{2}\Big\rceil+\Big\lfloor\frac{xq+h-q_0}{2}\Big\rfloor,
\]
we obtain that $S_\pm(x)=0$ if and only if $D_J(x)$ is odd and $D_J(x)\equiv\mp2\kappa\pmod{q_0}$, where $2\delta\inv a\kappa\equiv\delta u'\pmod{q_{0}}$. Here $D_J$ is non-decreasing and $|D_J(x)-(xq-q_0)|<1$. Consequently, since $xq-q_0\in(-q_0,0)$, we have $D_J(x)\in\{-q_0,\dots,0\}$. The odd numbers of this set are distinct modulo $q_0$, and the same parity argument gives a unique admissible value $D_J^*$, so $\{x\in (0,\tfrac12):\ S_+(x)S_-(x)=0\}=\{x\in(0,\tfrac12):D_J(x)=D_{J}^{*}\}=:I^{*}$.

\emph{Conclusion.} In both cases, the nonsingular points at which $S_+S_-=0$ are exactly the nonsingular points of an interval $I^*$. Moreover, the interior of $I^*$ contains only finitely many singular points, say $s_{1}<\dots <s_{m}$, which divide it into open intervals $J_{0},\dots, J_{m}$. Every point of $J_{i}$ is nonsingular and lies in $I^{*}$, so by \cite[Proposition~3.2]{CRS} $p$ is constant in a neighbourhood of it, and hence it is constant on the whole of $J_{i}$ by connectedness and continuity of $p$. Therefore, since $p$ is continuous at each $s_{i}$, the constants of the subintervals coincide, that is, $p$ is constant on the whole of $I^{*}$ and, consequently, it is constant on $\overline{I^*}$. Let $\mathcal P$ be a plateau. Again by \cite[Proposition~3.2]{CRS}, the nonsingular points of its interior lie in $I^*$ and they form a dense subset of $\mathcal P$, since the number of singular points is finite. Since every point of $\mathcal P$ is a limit of nonsingular interior points and all of them lie in $I^{*}$, it follows that $\mathcal P\subseteq\overline{I^*}$. On the other hand, $p$ is constant on $\overline{I^*}$, which is an interval, so the maximality of $\mathcal P$ gives $\mathcal P=\overline{I^*}$. Therefore, since $I^*$ does not depend on $\mathcal P$, we deduce that there is at most one plateau.
\end{proof}

\begin{theorem}\label{thm:12.5}
Conjecture~6.2 of \cite{CRS} is true for every squarefree $q$.
\end{theorem}

\begin{proof}
If $q$ is squarefree, so is its part $w$ coprime with $v$, while if $q$ is even, then $q\equiv2\pmod4$ with $q/2$ squarefree. The existence of a plateau when $2N_0\Lambda$ is odd is \cite[Theorem~6.1]{CRS}, the uniqueness is Theorem~\ref{thm:12.4} and the non-existence of plateaux in the remaining cases is Theorem~\ref{thm:12.3}.
\end{proof}

\begin{proof}[Proof of Theorem~\ref{thmE}]
It follows from Theorems~\ref{thm:12.5} and~\ref{thm:12.3}.
\end{proof}

\begin{remark}\label{rem:12.6}
Theorems~6.3 and~6.4 of \cite{CRS} are, respectively, the cases ``$q$ prime'' and ``$q$ squarefree with $2N_0\Lambda$ an even integer''. Theorem~\ref{thm:12.3} proves moreover the non-existence of plateaux for $2N_0\Lambda$ an even integer and every $q$ (using Theorems~\ref{thm:6.2} and~\ref{thm:6.6} and Corollary~\ref{cor:6.3}), as well as for every $v\ge2$ as long as the repeated primes of $q$ divide $v$. For irrational algebraic $\Lambda$, the non-existence of plateaux is \cite[Theorem~6.5]{CRS}; see also Remark~\ref{rem:irrational}.
\end{remark}

\section{Conjectures and open problems}\label{sec:open}

\begin{conjecture}\label{conj:13.2}
If $v\ge2$, the part $w$ of $q$ coprime with $v$ is odd and it is not the case that $v=2$ with $q$ odd, then $S=0$ if and only if $vq\mid L$.
\end{conjecture}

\begin{conjecture}\label{conj:13.3}
Theorem~\ref{thm:9.11} holds for every odd $w$, squarefree or not.
\end{conjecture}

\medskip\noindent\textbf{What is missing for Conjecture~6.2 in general.} By Theorems~\ref{thm:12.3} and~\ref{thm:12.4}, the following remain open: the non-existence of plateaux when $v\ge2$ ($v=2$ and $q$ odd not true simultaneously) and the part $w$ of $q$ coprime with $v$ is not squarefree (in particular, when $q$ is even with $4\mid q$ and $v$ odd), and the uniqueness when $q$ (or $q/2$, as the case may be) is not squarefree. Conjecture~\ref{conj:13.2} would settle the first one when $w$ is odd, while Conjecture~\ref{conj:13.3} would settle the second one for $q$ odd and $q\equiv2\pmod4$.

\medskip\noindent\textbf{The obstacle.} In both cases the obstacle are the odd primes $p$ with $p^2\mid w$. If $p^e\,\|\,w$ is odd with $e\ge2$, the $A_r$ of Lemma~\ref{lem:9.5} no longer need to vanish. Indeed, Lemma~\ref{lem:7.1} only gives that $r\mapsto A_r$ is $p^{e-1}$-periodic in the $p$-coordinate, and the quadratic residues that are units modulo $p^e$ are stable under translations by $p^{e-1}$, that is, if $s\equiv y^{2}\pmod{p^{e}}$ with $p\nmid y$, then $s+ip^{e-1}\equiv (y+jp^{e-1})^{2}\pmod{p^{e}}$ with $2yj\equiv i\pmod{p}$. Therefore, the argument that we carried out, replacing the $p$-th coordinate of $r$ by a quadratic non-residue in order to reach a contradiction, does not work, because an element of the form $ax^{2}\pmod{p^{e}}$ with $p\nmid x$ keeps that same form when a multiple of $p^{e-1}$ is added to it, something that did not happen when $e=1$, since there each residue could be moved to any other one.

\section{A table of examples}\label{sec:examples}

We collect in Table~\ref{tab:examples} below the examples of Section~\ref{sec:nonsquarefree}, together with the results that decide the vanishing in each case. In all of them the sum is considered in the setting of \eqref{eq:S}, that is, over intervals $I$ of length $q/\Lambda$ with no integers at their endpoints, and the conclusion is that $S\ne 0$ for every such interval (for Theorem~\ref{thm:4.7}, only for the intervals indicated in Example~\ref{ex:4.8}). Here $L$ is the number of integers in the corresponding interval and $w$ and $P$ are as in \eqref{eq:Pw}.

\begin{table}[!htbp]
\centering
\small
\renewcommand{\arraystretch}{1.3}
\begin{tabular}{@{}cccccc>{\raggedright\arraybackslash}p{5.4cm}>{\raggedright\arraybackslash}p{3.3cm}@{}}
\toprule
$q$ & $a$ & $\Lambda$ & $L$ & $w$ & $P$ & Key data & Deciding results \\
\midrule
$45$ & $2$ & $24/7$ & $\le 14$ & $45$ & $7$ & $3\mid u$, $3^2\mid q$: reduction to $(q',a',\Lambda')=(5,2,8/7)$, where $w=5$ is squarefree and $L\le 5<vq'/2$ & Theorem~\ref{thm:4.1} ($p=3$) + Theorem~\ref{thm:11.17} \\
$325$ & $1$ & $533/3$ & $\le 2$ & $325$ & $3$ & $L\le 2<3=\pmin(vq)$ & Remark~\ref{rem:4.3} \\
$35$ & $1$ & $29/3$ & $\le 4$ & $35$ & $3$ & $M=35$, $N=3$; for $I\cap\Z=\{0,1,2\}$, $f(k)\equiv 0,32,0 \pmod{35}$; $L=4\notin\N\langle 3,5,7\rangle$ & Theorem~\ref{thm:4.7}; Theorem~\ref{thm:11.17} (all $I$) \\
$15$ & $1$ & $17/16$ & $\le 15$ & $15$ & $16$ & $p=2$, $L\le 15<16=p^{v_2(q)+v_2(v)}$ & Corollary~\ref{cor:5.10}(1); Theorem~\ref{thm:11.17} \\
$28$ & $1$ & $61/15$ & $\le 7$ & $28$ & $15$ & $s_1=5$, $s_2=3$, $B=8$, $\alpha=5$; $L\le 7\le P-1-\alpha=9$ & Corollary~\ref{cor:5.9} \\
$8$ & $1$ & $17/15$ & $7,8$ & $8$ & $15$ & $s_1=5$, $s_2=3$, $B=8$, $\alpha=5$; $L\le 8\le P-1-\alpha=9$ & Corollary~\ref{cor:5.9} \\
$77$ & $1$ & $29/4$ & $10,11$ & $77$ & $4$ & $p=2$, $W=7$, $Q=2$, $R\in\{2,3\}$; $2Q+1=5<7$ & Corollary~\ref{cor:5.10}; Theorem~\ref{thm:11.17} \\
\bottomrule
\end{tabular}
\label{tab:examples}
\end{table}

\FloatBarrier
\vspace{-1cm}

\section*{Acknowledgements}
The author would like to thank his thesis advisor Fernando Chamizo, as well as Adri\'an Ubis and Carlos Cervi\~no, for their help throughout the whole process and for many interesting conversations that led to the content of this paper. The author would also like to thank his family for all their support and trust.

\section*{Declaration of AI use:}
During this research, the author used Claude (Anthropic; model Opus 5.5) to prove Theorems \ref{thm:9.9} and \ref{thm:9.11}. Claude's key
contribution was the reduction to the type of sums covered by
Lemma~\ref{lem:8.1}, instead of focusing only on the coefficients
$A_r$, as the author had originally intended. To arrive at it, Claude
built on the author's previous work in this article
(Sections~\ref{sec:integer} and~\ref{sec:nonsquarefree}) and
on~\cite{CRS}. The main ideas underlying the vanishing criterion are
the author's and were already present in his earlier proofs; Claude
helped to synthesize and generalize those arguments in order to prove
the two theorems. Claude also suggested the results in
Subsection~\ref{subsec:elementary}, which shorten the original proofs
and make the presentation more elegant. The author has independently
verified all these arguments and takes full responsibility for the
content of the article.

\end{document}